\documentclass[11pt,a4paper]{article}
\usepackage[T1]{fontenc}
\usepackage{lmodern,amsmath,amssymb,amsthm,mathtools}
\usepackage[hmargin=29mm,vmargin=26mm]{geometry}
\usepackage{microtype}
\usepackage{xcolor}
\usepackage{tikz}
\usepackage[hidelinks]{hyperref}
\hypersetup{pdftitle={Kähler immersions of Calabi's tubes into complex space forms},
  pdfauthor={Mirel Caibăr, Andrea Loi, Roberto Mossa}}
\numberwithin{equation}{section}
\newtheorem{theorem}{Theorem}[section]
\newtheorem{proposition}[theorem]{Proposition}
\newtheorem{lemma}[theorem]{Lemma}
\newtheorem{corollary}[theorem]{Corollary}
\theoremstyle{remark}
\newtheorem{remark}[theorem]{Remark}
\DeclareMathOperator{\sech}{sech}
\DeclareMathOperator{\arctanh}{arctanh}
\allowdisplaybreaks[1]
\newcommand{\R}{\mathbb R}
\newcommand{\C}{\mathbb C}
\title{K\"ahler immersions of Calabi's tubes into complex space forms}
\author{Mirel Caib\u{a}r, Andrea Loi, and Roberto Mossa}
\date{}
\begin{document}
\maketitle
\begin{NoHyper}
\renewcommand{\thefootnote}{}
\makeatletter
\renewcommand{\@makefntext}[1]{\noindent#1}
\makeatother
\footnotetext{
  \par\noindent
  Andrea Loi and Roberto Mossa acknowledge the support of the Fondazione di Sardegna through the
  project PRoBIKI, and of INdAM--GNSAGA (Gruppo Nazionale per le Strutture Algebriche,
  Geometriche e loro Applicazioni).}
\end{NoHyper}

\begin{abstract}
A nonempty open subset of Calabi's complete K\"ahler--Einstein tube of
complex dimension $n$ admits a K\"ahler immersion into a flat complex
Hilbert space if and only if $1\le n\le9$. In each of these dimensions
the entire tube admits a proper K\"ahler embedding into $\ell^2(\C)$.
The proof characterizes flat immersibility by positive definiteness of
a radial function on $\R^{n+2}$. It uses analytic constructions in
dimensions one and two, certified bounds on a strip in dimensions three
through nine, and moment inequalities in dimensions ten and higher.
At every positive scale we exclude local K\"ahler immersions into
finite-dimensional complex projective space for all $n\ge1$, and into complex
hyperbolic space, including the Hilbert ball, for $n\ge2$.
For $1\le n\le9$, every positive multiple admits a proper embedding into
projective Hilbert space. For each $n\ge10$, sufficiently small
positive multiples admit no local immersion into projective Hilbert space.
For each $2\le n\le9$, the normalized holomorphic bisectional curvature is
bounded between two strictly negative constants.
On the surface we also obtain a lower bound for
the excess of each moment of order at least two over its minimum given
the preceding moments.
\end{abstract}

\section{Introduction}

Calabi constructed a complete K\"ahler--Einstein metric of negative Ricci
curvature on the tube over a real ball \cite[pp.~19--24]{Calabi75}.
In dimension two it is not locally homogeneous. Wolf studied the
nonhomogeneity of the family \cite{wolf}. Loi and Zedda formulated the
immersion problem in \cite[\S7.2]{LZ18}. Their global symplectic
coordinates \cite[Theorem~1]{LZ} preserve the symplectic form, whereas
a K\"ahler isometry must also preserve the complex structure.
Umehara's theorems impose total geodesy for a K\"ahler--Einstein
submanifold of finite-dimensional flat or hyperbolic space
\cite[Theorems~2.1 and~2.3]{Umehara87}. The infinite-dimensional
hyperbolic obstruction at the standard scale on the surface was
recorded in \cite[Exercise~7.1, p.~93]{LZ18}.

The flat Hilbert embeddings in dimensions $2\le n\le9$ give
counterexamples to the flat rigidity
conjecture of Loi and Zedda \cite[Remark~10]{LZ11},
\cite[Conjecture~4.1]{LZ18}. Caib\u{a}r and Loi also gave
counterexamples on rescaled Thullen domains, where suitable flat
realizations coexist with hyperbolic ones \cite{CL}. For Calabi's
tubes of dimension $n\ge2$ the hyperbolic exclusion holds at every scale. Cristofori and
Zedda studied the surface from the point of view of quantization
\cite[Theorem~2 and \S3]{CZ}. For tubes over real balls, Khan
and Zheng proved nonpositive anti-bisectional curvature on polarized
pairs and a strictly negative upper bound for holomorphic sectional
curvature on polarized unit vectors
\cite[Corollary~1.5, Definition~1.6 and \S6.2]{KZ}.
For Calabi's tubes, they obtain these curvature bounds
by applying their K\"ahler--Ricci flow result to the auxiliary metric
with potential \(-\log(1-|x|^2)\) on the tube over the real unit ball.
For \(2\le n\le9\), Corollary~\ref{cor:curvature} gives two-sided
strictly negative bounds for ordinary holomorphic bisectional curvature
on every pair of nonzero complex tangent vectors.

To fix the normalization in each dimension $n\ge1$, let $Y=Y_n$ be
the even solution of
\[
 \left(\frac{Y'(r)}r\right)^{n-1}Y''(r)=e^{Y(r)},
 \qquad Y(0)=Y'(0)=0,\quad Y''(0)=1.
\]
Let $(-h_n,h_n)$ be the maximal interval of existence of $Y_n$, and set $R_n=h_n^2$.
Write $H_n(q)=Y_n(\sqrt q)$ for $0\le q<R_n$, and $Q_n(z)=\sum_{j=1}^n z_j^2$.
In the original complex coordinates,
\[
 \Omega_{R_n}=\{z\in\C^n:4|\Re z|^2<R_n\},\qquad
 (g_n)_{j\bar k}=\partial_{z_j}\partial_{\bar z_k}H_n(4|\Re z|^2).
\]
For $p_n=2H_n'$ the equation becomes
\[
 p_n^{\,n-1}(p_n+2qp_n')=e^{H_n},\qquad H_n(0)=0,\quad p_n(0)=1 .
\]
On the surface we omit the subscript, write $\rho=Q_2(z+\bar z)$,
and use the equivalent equation
\begin{equation}\label{eq:calabi}
 4H'(q)\bigl(H'(q)+2qH''(q)\bigr)=e^{H(q)},\qquad
 H(0)=0,\quad H'(0)=\tfrac12 .
\end{equation}
In this normalization $\operatorname{Ric}(g_n)=-g_n$. We use the
standard Fubini--Study potential $\log(1+\|Z\|^2)$ and the ball
potential $-\lambda^{-1}\log(1-\lambda\|Z\|^2)$ for
$\mathbb{CH}^N_\lambda$. The symbol $N=\infty$ denotes the separable
Hilbert target. A K\"ahler immersion is a holomorphic isometric immersion.
An embedding is an immersion that is a homeomorphism onto its image.
A map is proper if the inverse image of every compact set is compact.

\begin{theorem}\label{thm:main}
\leavevmode
\begin{enumerate}
\renewcommand{\labelenumi}{\textup{(\roman{enumi})}}
\item For each $n\ge1$, the following conditions are equivalent.
\begin{enumerate}
\renewcommand{\labelenumii}{\textup{(\alph{enumii})}}
\item Some nonempty open subset of $(\Omega_{R_n},g_n)$ admits a
K\"ahler immersion into a flat complex Hilbert space.
\item The entire tube $(\Omega_{R_n},g_n)$ admits a proper
K\"ahler embedding into $\ell^2(\C)$.
\item $1\le n\le9$.
\end{enumerate}
\item For every $n\ge2$, $c>0$, $\lambda>0$, and finite or countably
infinite target dimension $N$, no nonempty open subset of
$(\Omega_{R_n},cg_n)$ admits a K\"ahler immersion into
$\mathbb{CH}^N_\lambda$.
\end{enumerate}
\end{theorem}

\begin{corollary}\label{cor:projective}
For $1\le n\le9$, every positive multiple of $g_n$
admits a proper K\"ahler embedding into projective Hilbert space.
For every $n\ge1$ and $c>0$, no nonempty open subset of
$(\Omega_{R_n},cg_n)$ admits a K\"ahler immersion into finite-dimensional
complex projective space.
For each $n\ge10$ there is an $\epsilon_n>0$ such that, for
$0<c<\epsilon_n$, no nonempty open subset of $(\Omega_{R_n},cg_n)$
admits a K\"ahler immersion into projective Hilbert space.
\end{corollary}

For the hyperbolic target, dilation by $\sqrt\lambda$ in the ball
coordinates converts an immersion of $cg_n$ for parameter $\lambda$
into one of $c\lambda g_n$ for parameter $1$. In projective space
the automorphism given in affine coordinates by
$Z\mapsto\sqrt\lambda\,Z$ pulls back the standard potential to
$\log(1+\lambda\|Z\|^2)$. Allowing every positive $c$ therefore
also covers the normalization $\lambda^{-1}\log(1+\lambda\|Z\|^2)$.

Proposition~\ref{prop:criterion} reduces the flat problem to a question
about the Fourier transform of a radial measure on $\R^{n+2}$. In
dimension two, Theorem~\ref{thm:positive} gives a pointwise lower bound
for its density. We use this stronger estimate for the moment
inequalities in Appendix~\ref{sec:quadrature}. For $3\le n\le9$ we
prove positivity by estimating a weighted integral along the boundary
of a strip (Sections~\ref{sec:strip}--\ref{sec:positive} and
Appendix~\ref{sec:numeric}). For $10\le n\le99$ a negative Hankel
determinant rules out a flat immersion. For every $n\ge97$ a
Gaussian comparison gives an obstruction using only six moments
(Sections~\ref{sec:finite} and~\ref{sec:high}). The hyperbolic and
projective assertions are proved in Sections~\ref{sec:hyperbolic}
and~\ref{sec:projective}.

The computational supplement contains the programs, data and output for
the strip estimates, the Gram determinants and the polynomial identity
in the Gaussian argument. Appendix~\ref{sec:numeric} gives the
instructions for reproducing these calculations.

\section{The radial equation}\label{sec:real}

Set \(G(k)=-H(-k^2)\) and \(V(k)=G'(k)\). The substitution \(q=-k^2\)
in \eqref{eq:calabi} gives
\begin{equation}\label{eq:real}
        VV'=ke^{-G},\qquad G'=V,\qquad
        G(0)=V(0)=0,\quad V'(0)=1.
\end{equation}
In particular \(\phi(k)=V(k)/k=2H'(-k^2)\), with \(\phi(0)=1\).

In dimension \(n\), the same substitution gives
\(G_n(k)=-H_n(-k^2)\), \(V_n(k)=k p_n(-k^2)=G_n'(k)\), and
\(V_n^{\,n-1}V_n'=k^{n-1}e^{-G_n}\). We suppress the subscripts
in the following lemma and its proof.

\begin{lemma}\label{lem:real}
In each dimension \(n\ge1\) the normalized analytic germ is unique.
The functions \(G,V\) continue along the entire real axis, \(G\) is
even, \(V\) is odd, and \(V'>0\). For some \(a>0\),
\[
   V(x)\longrightarrow a,\qquad G(x)=ax+O(1)
                                      \qquad (x\to+\infty).
\]
For large \(x\), \(a-V(x)\) lies between two positive constant multiples
of \((1+x)^{n-1}e^{-ax}\).
\end{lemma}
\begin{proof}
Writing \(V(k)=kU(k)\) and integrating the equation for \(V^n\) yields
\[
 U(k)=\left(n\int_0^1 t^{n-1}\exp\left\{-\int_0^{tk}uU(u)\,du\right\}dt\right)^{1/n},
\]
with root equal to one at zero. On the ball
\(\|U-1\|_\infty\le1/2\) of bounded holomorphic functions on a
sufficiently small disk, the right side maps the ball to itself
and is a contraction: the inner integral has operator norm at most
half the squared radius, and the exponential and the chosen root have
bounded derivatives on the resulting ranges. Reflection \(k\mapsto-k\) and complex conjugation preserve the
fixed-point equation. Uniqueness therefore makes the solution even
and real on the real axis. Integration gives the even
germ \(G\), hence \(H\); conversely every normalized \(H\) satisfies
this integral equation after substitution.

For \(x>0\), the identity \(V(x)^n=n\int_0^x u^{n-1}e^{-G(u)}\,du\)
keeps \(V\) positive and increasing. Thus \(G\ge0\), \(V(x)\le x\),
and the regular system away from \(x=0\) extends the solution through
every finite positive point. Once \(V(x)\ge c>0\), we have
\(G(x)\ge cx-O(1)\); the integral for \(V^n\) now converges at
infinity. Its positive \(n\)-th root \(a\) is the limit of \(V\).
Integration from \(x\) to infinity gives \(a-V(x)=O((1+x)^{n-1}e^{-cx})\),
so \(G(x)-ax\) has a finite limit. Substitution back into the same
tail integral gives the two-sided estimate with exponent \(a\).
\end{proof}

On the positive real branch the radial eigenvalue of the Hermitian
metric is \(p_n+2qp_n'\), and for \(n\ge2\) the tangential
eigenvalue is \(p_n\). Both expressions equal one at zero. For
\(n\ge2\) their product \(p_n^{n-1}(p_n+2qp_n')=e^{H_n}\)
precludes a zero of either expression. For \(n=1\) the radial
eigenvalue is \(e^{H_1}>0\). Thus the metric is positive throughout
the tube.

\subsection{The normalized Taylor coefficients}
Suppress the subscript $n$ on $p_n$.
The same coefficient recurrence will give both the analytic germ and the moments used below. Set $b=2qp'/p$, $p_0=1$, $b_0=0$, and write $p_j,b_j$ for the coefficients of $q^j$. The equation reads $p^n(1+b)=e^{H_n}$. Logarithmic differentiation gives
\[
 2q p'=pb,\qquad 2q b'=(1+b)(qp-nb).
\]
Since $p(1+b)=p+2qp'$, comparison of coefficients gives, successively for $j\ge1$,
\begin{equation}\label{eq:coeff}
 \begin{split}
 (n+2j)b_j&=(2j-1)p_{j-1}-n\sum_{i=1}^{j-1}b_i b_{j-i},\\
 2j p_j&=\sum_{i=1}^j b_i p_{j-i}.
 \end{split}
\end{equation}

The recurrence therefore determines the Taylor series of the unique
normalized germ. The disk estimate in Appendix~\ref{sec:numeric} gives the quantitative
bound $|p(q)|\le4/3$ on $|q|\le(n+4)/8$.

\subsection{The positive real axis and the maximal radius}
Write $m=n+1$, $c=(n-1)/n$, $Y(r)=H_n(r^2)$ and $P=Y'$. For $n\ge2$ the real equation $P^{n-1}P'=r^{n-1}e^Y$ gives $P(r)=r+O(r^3)$ and $P'>0$. Put $T=m/P$ and $E=P'/P-P/m-c/r$. Two identities will control the real and complex approaches to the endpoint:
\[
 T'=-1-(c/r+E)T,\qquad
 (P^n E)'=cP^n/r^2 .
\]
For the second, differentiate $P^n E=r^{n-1}e^Y-P^{n+1}/m-cP^n/r$ and substitute $(P^n)'=nr^{n-1}e^Y$. The terms containing $e^Y$ cancel. Integrating from zero gives
\[
 E(r)=c\int_0^r\left(\frac{P(s)}{P(r)}\right)^n\frac{ds}{s^2},
 \qquad 0\le E(r)\le\frac1{nr},\qquad
 \frac cr\le\frac cr+E(r)\le\frac1r .
\]
Here $P(r)/r$ increases by $P(r)^n/r^n=n\int_0^1 t^{n-1}e^{Y(rt)}dt$. Since $T$ is positive and $T'\le-1$, the solution has a finite
endpoint $h$. If $P$ were bounded, then $Y$ would be bounded and the
regular equation would extend both functions past $h$. If $Y$ were
bounded, the integrated radial equation would bound $P$ as well.
Hence $Y(r)\to+\infty$ and $T(r)\to0$ as $r\uparrow h$. Integrating
$(rT)'\ge-r$ and $T'\le-1$ from $r$ to $h$ gives
\[
 d\le T(r)\le d\left(1+\frac d{2r}\right),\qquad d=h-r .
\]
Since $d\le T(r)$, the upper bound on $T(r)$ also gives $T(r)\le d+T(r)^2/(2r)$. Hence a single value of $P(r)$ gives the height bounds
\begin{equation}\label{eq:height-enclosure}
 r+T(r)-\frac{T(r)^2}{2r}\le h\le r+T(r),\qquad T(r)=\frac{n+1}{P(r)} .
\end{equation}

\section{The flat embedding and a radial Fourier criterion}\label{sec:embedding}
\label{sec:criterion}

We use the Fourier transform
$\widehat f(\xi)=\int e^{-i\xi\cdot y}f(y)\,dy$ and the Hermitian
inner product conjugate-linear in its first argument.
Write $H=H_n$, $G=G_n$, $p=p_n$ and $h=h_n$, and set
$\phi(r)=G'(r)/r=p(-r^2)$, with $\phi(0)=1$. We use $(a)_j=a(a+1)\cdots(a+j-1)$, with $(a)_0=1$, and $[q^j]$ for coefficient extraction. The real continuation of $G$ is defined for all $r\ge0$ by Section~\ref{sec:real}.
A continuous function $f$ on $\R^d$ is positive definite if the matrix
$(f(x_i-x_j))_{i,j=1}^k$ is positive semidefinite for every finite set of points.

\begin{proposition}\label{prop:criterion}
In each complex dimension $n\ge1$ the following conditions are equivalent:
\begin{enumerate}
\item some nonempty open subset of the Calabi tube admits a flat holomorphic isometric immersion;
\item $\phi(|\xi|)$ is positive definite on $\R^{n+2}$;
\item the whole tube admits a proper holomorphic isometric embedding into $\ell^2(\C)$.
\end{enumerate}
\end{proposition}
\begin{proof}
Put $\tau=(\Delta G)/n$, with $G$ viewed as a radial function on $\R^n$.
Write $\tau(r)$ for its value at $r e_1$. The radial Laplacian gives
\[
 \phi(r)=n\int_0^1v^{n-1}\tau(rv)\,dv,\qquad
 \tau(r)=\phi(r)+r\phi'(r)/n.
\]
\emph{The trace and the radial measure.} We first show that (2) is equivalent to positive definiteness of $\tau$ on $\R^n$. Let $B_d(t)$ be the characteristic function of the first coordinate of a uniform point on $S^{d-1}$. The projection of normalized area on $S^{n+1}$ to the first $n$ coordinates is normalized volume on the unit ball (the remaining polar angle gives area element $dx\,d\gamma$). Consequently $B_{n+2}(t)=n\int_0^1v^{n-1}B_n(vt)\,dv$. By Bochner's theorem \cite{bochner} (see also \cite{daley}) and rotation invariance, the two radial representations $\tau(r)=\int B_n(rs)\,d\lambda(s)$ and $\phi(r)=\int B_{n+2}(rs)\,d\lambda(s)$ are therefore equivalent, with the same probability law $\lambda$.

Under (1), Calabi's continuation theorem \cite[Theorems~4--5]{Calabi53} gives a global immersion $U$ on the simply connected tube. Polarizing the metric on the imaginary slice gives
\[
 n\tau(|y-v|)=\sum_k\langle \partial_k U(iv),\partial_k U(iy)\rangle.
\]
Indeed near zero the polarized metric is the Hessian of $H_n(\sum_k(z_k+\bar w_k)^2)$; the trace at $z=iy$, $w=iv$ is $\Delta G(y-v)$. Real analyticity extends the identity to all $y,v$. Thus $\tau$ is positive definite.

\emph{Construction of the embedding.} Conversely suppose (2) and put $d\mu=d\lambda(s)\,d\sigma_n(\theta)$, where $\sigma_n$ is normalized area on $S^{n-1}$. The characteristic function of $s\theta_1$ is $\tau(t)$. Along the imaginary axis it has the analytic continuation $\tau(it)=\Delta Y(t)/n$ for $|t|<h$, where $\Delta Y(t)$ denotes the radial Laplacian at $te_1$. The theorem of Lukacs and Sz\'asz on analytic characteristic functions \cite[Theorem~2]{lukacs} gives
\[
 \int e^{ts\theta_1}\,d\mu=\tau(it)\qquad (|t|<h).
\]
Indeed, a finite boundary of convergence would give a singularity on the imaginary axis. For $0<a<t<h$ the cap $\theta_1\ge a/t$ has positive area, so $\int e^{as}\,d\lambda(s)<\infty$.
The embedding is
\begin{equation}\label{eq:map}
 F_n(z)(s,\theta)=\sqrt n\,\frac{e^{s\theta\cdot z}-1}{s}
 \qquad\text{in } L^2(\mu).
\end{equation}
Write $F=F_n$. At $s=0$ we take the continuous limit
$F(z)(0,\theta)=\sqrt n\,\theta\cdot z$.
On each compact subset of the tube choose $a$ with
$\sup_z 2|\Re z|<a<h_n$. The exponential moment of order $a$
gives local uniform convergence in Hilbert norm under truncation
of the $s$ variable.
This proves holomorphy. To identify its metric consider the real radial functions
\[
 Y_0(u)=n\int \frac{\cosh(s\theta\cdot u)-1}{s^2}\,d\mu,\qquad
 G_0(u)=n\int \frac{1-\cos(s\theta\cdot u)}{s^2}\,d\mu .
\]
At $s=0$ both quotients have the value $(\theta\cdot u)^2/2$. The two functions vanish at $u=0$ and have Laplacians $n\tau(i|u|)$ and $n\tau(|u|)$, respectively. A radial harmonic function regular at zero is constant, so $Y_0=Y$ for $|u|<h$ and $G_0=G$ on $\R^n$. Direct differentiation of \eqref{eq:map} gives $\langle\partial_k F(z),\partial_j F(z)\rangle=(\partial_j\partial_kY_0)(2x)=g_{j\bar k}(z)$, with real derivatives on $Y_0$.

\emph{Injectivity and properness.} For $z=x+iy$, $w=u+iv$, average the squared difference of the two exponentials at $\theta$ and $-\theta$. The result is
\[
 2\cosh(s\theta\cdot(x+u))\{\cosh(s\theta\cdot(x-u))-\cos(s\theta\cdot(y-v))\}.
\]
Using $\cosh t\ge1+t^2/2$ and integrating over $s$ and $\theta$ gives
\[
 \|F(z)-F(w)\|^2
 \ge \|F(x)-F(u)\|^2+2G(|y-v|)
 \ge |x-u|^2+2G(|y-v|).
\]
Since $G(0)=0$ and $G$ is strictly increasing on the positive ray, $F$ is injective.
Moreover, $\|F(x)\|^2=Y(2|x|)-2Y(|x|)$ tends to infinity as
$2|x|\uparrow h$, and $G(|y|)\to\infty$ as $|y|\to\infty$.
The first inequality with $w=0$ therefore makes
$\{z:\|F(z)\|\le C\}$ compact for each $C\ge0$. Every convergent
sequence of image points thus has a subsequence whose preimages converge
in the tube. Continuity and injectivity give a closed image and a
continuous inverse on it. The same compactness proves properness.
The separable space $L^2(\mu)$ embeds linearly and isometrically in
$\ell^2(\C)$. Restriction to an open subset gives (3) $\Rightarrow$ (1).

\emph{Moments.} Let $S$ be the radius of a random vector with the radial probability
distribution on $\R^d$, $d=n+2$, whose Fourier transform is $\phi$.
The distribution of $S$ is $\lambda$. Its exponential moments justify
differentiation and yield
\begin{equation}\label{eq:radial-moments}
 M_j=\mathbb E S^{2j}=(-\Delta)^j\phi(|\xi|)\big|_{\xi=0}
 =4^jj!(d/2)_j p_j .
\end{equation}
The last equality follows from $\Delta |\xi|^{2k}=4k(k+d/2-1)|\xi|^{2k-2}$.
\end{proof}

The same Fourier law gives the centered diastasis formula in any
dimension in which the equivalent conditions of Proposition~\ref{prop:criterion} hold. Indeed,
$H_n(q)$ is given by the integral defining $Y_0$ on the line
$u=\sqrt q\,e_1$. That integral is even in $\sqrt q$ and defines
a holomorphic function on $|q|+\Re q<2R_n$, because
$|\Re\sqrt q|^2=(|q|+\Re q)/2$ and the radius law has every exponential
moment of order less than $h_n$. For $z,w\in\Omega_{R_n}$,
$Q_n(z+\bar w)$, $Q_n(z)$ and $Q_n(\bar w)$ lie in this parabola,
since $(|Q_n(u)|+\Re Q_n(u))/2\le|\Re u|^2$.
Angular integration in \eqref{eq:map} gives
\begin{equation}\label{eq:geometry-gram}
 \langle F_n(w),F_n(z)\rangle
   =H_n(Q_n(z+\bar w))-H_n(Q_n(z))-H_n(Q_n(\bar w)).
\end{equation}
In particular the squared norm is the diastasis at zero.

In dimension one the explicit expression
$Y_1(r)=-2\log\cos(r/\sqrt2)$ gives $h_1=\pi/\sqrt2$. The function $w=\tan(z/\sqrt2)$ maps the tube onto
the disk, and the potential $-2\log(1-|w|^2)$ gives the proper
flat embedding $\bigl(\sqrt{2/j}\,w^j\bigr)_{j\ge1}$.
Here the norm diverges as $|w|\to1$, and the first coordinate
gives injectivity.

\begin{theorem}[Analytic surface estimate]\label{thm:positive}
The first singular point of \(V\) on the positive imaginary axis is
\(ih\), with \(0<h<\infty\). The radius of convergence of the Taylor series of \(H\) at zero equals
the positive real endpoint \(R=h^2\), where \(H(q)\to+\infty\)
as \(q\uparrow R\). For \(d=4,5\),
\(\phi(|\xi|)\) on \(\mathbb R^d\) is the Fourier transform of a
probability density \(f_d\). At each radius \(s>0\) this density
exceeds \(1-\pi^{-2}\) times the strictly positive radial density whose
Fourier transform is
\[
                  \frac{a}{|\xi|}\tanh\!\left(\frac{\pi|\xi|}{2h}\right).
\]
\end{theorem}

Here $d$ is the real Fourier dimension and $h=\sqrt{R_2}$.
Appendices~\ref{sec:inverse}--\ref{sec:comparison} prove the
estimate without a computer calculation. The case $d=4$ gives
the flat surface embedding by Proposition~\ref{prop:criterion}.

\section{A Fourier estimate from the boundary of a strip}\label{sec:strip}
\begin{lemma}\label{lem:strip}
Suppose $V$ is odd, real on $\R$, holomorphic in $|\Im k|<h$, and holomorphic across the upper boundary away from $ih$. Suppose also that $V(k)-q/(k-ih)$ is bounded near $ih$ on the strip side, with $q>0$, and that $V(x+iy)$ is bounded for large $|x|$, uniformly for $|y|\le h$. Put $v(x)=\Im V(x+ih)$ for $x\ne0$. If
\[
 K:=\frac{1}{\pi q}\int_{\R}(1+x^2/h^2)^2 |v(x)|\,dx<1,
\]
then $V(|\xi|)/|\xi|$, with value $V'(0)$ at the origin, is the Fourier transform of a positive finite measure on $\R^{11}$. It is therefore positive definite in every dimension $d\le11$.
\end{lemma}
\begin{proof}
\emph{The Fourier transform on the line.} Put $d\omega=\pi q\,\delta_0+v(x)\,dx$, an even real measure. On $0<y<h$ the Poisson kernel for the upper edge and its Fourier transform are
\[
 P_y(x)=\frac1{2h}\Im\tanh\frac{\pi(x+iy)}{2h},\qquad
 \widehat P_y(s)=\frac{\sinh(ys)}{\sinh(hs)},
\]
where $\widehat f(s)=\int e^{-isx}f(x)\,dx$ \cite[Appendix~B]{strippoisson}. Subtracting $\pi qP_y$ from $\Im V(x+iy)$ cancels the singular term at $ih$. The difference is bounded and harmonic, vanishes on the lower edge and has upper boundary values $v$ almost everywhere. Uniqueness of the bounded Poisson extension gives $\Im V(x+iy)=(P_y*\omega)(x)$. Taking the normal derivative at $y=0$ and using the Cauchy--Riemann equations gives
\[
 \widehat {V'}(s)=\frac{s\,\widehat\omega(s)}{\sinh(hs)}.
\]
The differentiated kernel is integrable, and its Fourier transform decays exponentially. Fourier inversion followed by integration from zero now yields, for $a\ge0$,
\[
 \frac{V(a)}a=4\pi\int_0^\infty\frac{\sin(as)}{as} f_3(s)s^2\,ds,\qquad
 f_3(s)=\frac{\widehat\omega(s)}{4\pi^2s\sinh(hs)}.
\]
At $a=0$ the quotients have their limiting values. This is the radial Fourier transform in $\R^3$.

\emph{The density in dimension eleven.} If $f_d(s)$ is a radial density in $d$ dimensions, a candidate for a density in $d+2$ dimensions with the same radial transform is $f_{d+2}(s)=-f_d'(s)/(2\pi s)$. Indeed, integrating out the last two coordinates gives $2\pi\int_s^\infty t f_{d+2}(t)\,dt=f_d(s)$ when $f_d$ tends to zero at infinity \cite{GT}. We apply this construction four times and check positivity at each step.

Set $D=-s^{-1}\partial_s$, $U_z(s)=e^{-zs}/s$ and $\lambda_j=(2j+1)h$. Expanding $1/\sinh(hs)$ as a geometric series gives
\[
 f_3(s)=\frac1{2\pi^2}\sum_{j\ge0}\int_{\R} U_{\lambda_j+ix}(s)\,d\omega(x).
\]
For $0\le m\le4$, $D^mU_z=e^{-zs}s^{-2m-1}Q_m(zs)$, where $Q_m$ is a polynomial of degree $m$ with nonnegative coefficients. Indeed $Q_0=1$, and differentiation sends each monomial $t^k$ of $Q_m$ to $(2m+1-k)t^k+t^{k+1}$ in $Q_{m+1}$. Since $|\lambda+ix|/\lambda\le(1+x^2/h^2)^{1/2}$ for $\lambda\ge h$,
\[
 |D^m U_{\lambda+ix}|\le (1+x^2/h^2)^2 D^m U_\lambda.
\]
The atom of $\omega$ thus contributes $\pi q D^m U_\lambda$ and the remaining integral has modulus at most $\pi q K D^m U_\lambda$. Their sum is positive. The same bound justifies differentiation on compact subsets of $s>0$ and gives decay at infinity. Therefore $f_{3+2m}=(2\pi)^{-m}D^m f_3$ is positive for $0\le m\le4$. The density $f_3$ is integrable in $\R^3$ by its displayed formula. Successive projection and Tonelli's theorem give each density the same finite mass and radial transform. Taking $m=4$ proves the assertion.
\end{proof}

For an application of this lemma to \eqref{eq:map}, project $f_{11}(\lvert y\rvert)\,dy$ onto $\R^{n+2}$ and take the law of the length of the projected vector. Its mass is $V'(0)=1$.

\section{Existence of a flat embedding for \texorpdfstring{$3\le n\le9$}{3 ≤ n ≤ 9}}\label{sec:positive}
Let $3\le n\le9$. We apply Lemma~\ref{lem:strip} with residue $q=n+1$.
We first bound the difference $V(k)-(n+1)/(k-ih)$ near $ih$, then estimate the boundary
integral using the enclosures in Lemma~\ref{lem:strip-bounds}.
\subsection{Behavior near the axial singularity}
Put $m=n+1$ and fix $0<d\le h/39$. Starting at $r_0=h-d$, continue along either quarter circle $|r-h|=d$, $\Re r\le h$. Suppose $|T-(h-r)|\le d/12$ on the part already traversed, as holds initially by Section~\ref{sec:real}. Along that arc $(11/12)d\le |T|\le(13/12)d$. Set $u=13/11$. Integrating $(E/T^n)'=c/(r^2T^n)$ along the arc of length at most $\pi d/2$, and using $E(r_0)\le1/(nr_0)$, gives
\[
 |c/r+E|\le \frac{c+u^n/n}{r_0}
       +\frac{c\pi d u^n}{2r_0^2}<\frac{8}{5h}.
\]
Indeed $(u^n-1)/n$ increases with $n$, as is seen by averaging $1,u,\ldots,u^{n-1}$. Thus $c+u^n/n\le 1+(u^9-1)/9<25/18$, while $u^9<9/2$, $c\le8/9$ and $r_0\ge38h/39$. Integration of $(T-(h-r))'=-(c/r+E)T$ now gives the strict bound
\[
 |T-(h-r)|\le \frac{d^2}{2r_0}+\frac{\pi d}{2}\frac{8}{5h}\frac{13d}{12}
 <\frac{13d^2}{4h}\le\frac d{12}.
\]
This prevents a first exit. Since $|T|\ge11d/12$, the equations for $T$ and $E$, with $E'=nET'/T+c/r^2$, admit continuation to and across both endpoints $h\pm id$. Neighboring arcs start on the same real branch and agree by uniqueness. Under $k=ir$ they cover the punctured lower half-disk and extend across its horizontal boundary away from $ih$. Using $V(ir)=im/T(r)$ gives
\[
 \left|V(k)-\frac m{k-ih}\right|
 \le \frac{39m}{11h}\qquad(0<|k-ih|\le h/39,\ \Im k\le h).
\]

\subsection{The three contributions to the boundary integral}
Take $\delta=1/32$. The height enclosures in Appendix~\ref{sec:numeric} give $13/5<h<5$. For $0<x\le\delta$, the pole term $m/x$ is real. After reflection to the negative axis and normalization, the contribution to $K$ is at most
\[
 \frac{2\delta}{\pi}\frac{39}{11h}(1+\delta^2/h^2)^2<\frac1{35}.
\]
On $\delta\le |x|\le8$, the Taylor disks in
Appendix~\ref{sec:cover} give a contribution less than $2/3$.
For $|x|\ge8$, the bounds on $V(8)$ and $V'(8)$ give a contribution
less than $1/20$. Lemma~\ref{lem:strip-bounds} supplies both estimates
and the continuation of the same branch of $V$ up to the boundary.
Consequently
\[
 K<\frac1{35}+\frac23+\frac1{20}<\frac34.
\]
Lemma~\ref{lem:strip} gives positive definiteness on $\R^{11}$ and
hence, by restriction, on $\R^{n+2}$. Proposition~\ref{prop:criterion}
now gives a proper global K\"ahler embedding in each of the seven dimensions.

\section{A Gram matrix obstruction in dimensions ten through ninety-nine}\label{sec:finite}
Let $10\le n\le99$. Suppose a nonempty open subset of the tube admits a flat holomorphic isometric immersion. By Calabi's continuation theorem the whole tube admits such an immersion. Its restriction $f$ to the central coordinate line $z\mapsto(z,0,\ldots,0)$ has metric coefficient $Y''(z+\bar z)$, where $Y$ is extended evenly. Polarizing near the origin gives
\[
 \langle f'(w),f'(z)\rangle=Y''(z+\bar w).
\]
The same conclusion holds if one assumes only an immersion on an open subset of the central line, since this line is a simply connected strip with a real analytic metric.

For $j\ge0$ put $m_j=Y^{(2j+2)}(0)=(2j+1)!p_j$. Differentiate the identity $2a+1$ times in $z$ and $2b+1$ times in $\bar w$ at zero. Then
\[
 \langle f^{(2b+2)}(0),f^{(2a+2)}(0)\rangle=m_{a+b+1}.
\]
In particular $H_d=(m_{a+b+1})_{0\le a,b<d}$ is a Gram matrix, so $\det H_d\ge0$. In each dimension below, the indicated determinant is strictly negative:
\[
\begin{array}{c|rrrrr}
 n &10&11\text{--}14&15\text{--}18&19\text{--}27&28\text{--}99\\
 d &350&79&23&15&11
\end{array}
\]
All entries follow from $p_0,\ldots,p_{2d-1}$ by
\eqref{eq:coeff}. We certify the signs of the unscaled determinants
by interval arithmetic with outward rounding. The supplement includes
the complete implementation in \texttt{VerifyGramIntervals.py}.
For the Desnanot--Jacobi recurrence, write $D_k^{(j)}=\det(m_{j+a+b})_{0\le a,b<k}$. Starting with $D_0^{(j)}=1$ and $D_1^{(j)}=m_j$, compute
\[
 D_{k+1}^{(j)}=\frac{D_k^{(j)}D_k^{(j+2)}-(D_k^{(j+1)})^2}{D_{k-1}^{(j+2)}}.
\]
Each interval divisor excludes zero in the runs of the
algorithm. For $n=10$ the resulting enclosure is
\[
 -1.147<10^{-421126}D_{350}^{(1)}<-1.146.
\]
These signs contradict the Gram matrix inequality in every dimension
from ten through ninety-nine. The supplement also verifies the signs
by a second calculation, using Arb in dimension ten and exact rational
arithmetic in the remaining dimensions.

\section{Six moments in every dimension at least ninety-seven}\label{sec:high}
Fix $n\ge97$ and suppose that a nonempty open subset admits a flat
K\"ahler immersion. By Proposition~\ref{prop:criterion}, $\phi$ is the Fourier
transform of a radial probability measure on $\R^{n+2}$. Let $X$ have
this distribution and set $Y_*=|X|^2$. Write
$L(w)=\mathbb E e^{-wY_*}$ for its Laplace transform. The moments
$M_j=\mathbb E Y_*^j$ are
given by \eqref{eq:radial-moments}.

The radial equation gives a useful monotonicity property. Substituting $t=ru$ in the integral for $V(r)^n$ gives
\[
 V'(r)=e^{-G(r)/n}\left(n\int_0^1 u^{n-1}e^{G(r)-G(ru)}\,du\right)^{-(n-1)/n}.
\]
For $0\le u\le1$ the exponent $G(r)-G(ru)$ is increasing in $r$, since its derivative is $V(r)-uV(ru)\ge0$. Both factors in the formula for $V'$ are therefore nonincreasing. In particular $0<V'(r)\le V'(0)=1$.

For a standard Gaussian vector $Z$ independent of $X$, compute
$\mathbb E\cos(\sqrt{2w}\,X\cdot Z)$ by conditioning on each variable
in turn. Since $\phi(r)=V(r)/r$, this gives
\[
 \sqrt w\,L(w)=\mathbb E_Z
   \frac{V(\sqrt{2w}\,|Z|)}{\sqrt2\,|Z|},\qquad
 F(w):=L(w)+2wL'(w)=\mathbb E_Z V'(\sqrt{2w}\,|Z|).
\]
For $w>0$ the derivative of the first integrand with respect to $w$
is $V'(\sqrt{2w}\,|Z|)/(2\sqrt w)$, bounded locally uniformly in $w$
because $0<V'\le1$. This proves the second identity by dominated
convergence. As $V'$ is nonincreasing, so is $F$. The functions
$y^j e^{-wy}$ are bounded for $y\ge0$ locally uniformly in $w>0$,
so $L$ and $F$ are differentiable there. Hence $F\ge0$ and $F'\le0$. At $w=2$, the inequality
$F-(4/9)wF'\ge0$ reads
\[
 \mathbb E\big[(1-8Y_*/3)(1+4Y_*/3)e^{-2Y_*}\big]\ge0.
\]

Put $P(y)=(3-8y)(3-y)(4-y)^2(8-y)^2$. To compare the two tests, let
\[
 R(y)=\frac{e^{2y}(3-y)(4-y)^2(8-y)^2}{1+4y/3}.
\]
For $0\le y<3$, logarithmic differentiation gives
\[
 2-\frac{R'(y)}{R(y)}=\frac1{3-y}+\frac2{4-y}+\frac2{8-y}+\frac1{3/4+y}.
\]
By Cauchy--Schwarz the right-hand side is at least
\[
 \frac{(13+18+8+19)^2}{13^2(3-y)+(18^2/2)(4-y)+(8^2/2)(8-y)+19^2(3/4+y)}
 =\frac{13456}{6727-8y}>2.
\]
Thus $R$ decreases through $R(3/8)>0$ on $[0,3]$ and $R\le0$ beyond
$3$. Multiplication by $3-8y$ shows that
$P(y)\ge3R(3/8)(1-8y/3)(1+4y/3)e^{-2y}$ for every $y\ge0$.
Consequently $\mathbb E P(Y_*)\ge0$.

From \eqref{eq:coeff} and \eqref{eq:radial-moments},
$\mathbb E P(Y_*)=A(n)/[(n+2)^5(n+4)^2(n+6)]$.
Substituting the first six coefficients from \eqref{eq:coeff}
and collecting powers gives
\[
\begin{aligned}
 A(n)&=-416n^8+35276n^7+371252n^6+8382160n^5\\
     &\quad+137703968n^4+1127293888n^3+5794947136n^2\\
     &\quad+18558607616n+26110955520 .
\end{aligned}
\]
In particular $A(97)=-15633074302358832$,
$A(100)=-162368877868922880$ and all coefficients below degree eight are positive.
It follows that $A(n)/n^8$ decreases for $n>0$ and hence
$\mathbb E P(Y_*)<0$ for every $n\ge97$, the required contradiction.

Section~\ref{sec:criterion} gives the embeddings for $n=1,2$ and
Section~\ref{sec:positive} gives them for $3\le n\le9$.
Section~\ref{sec:finite} excludes local flat immersions for
$10\le n\le99$, and the Gaussian argument above excludes them for
every $n\ge97$. Both obstructions apply in dimensions $97$, $98$ and $99$.
These results prove Theorem~\ref{thm:main}(i).

\section{The hyperbolic obstruction}\label{sec:hyperbolic}

We restrict the polarized diastasis to the imaginary coordinate line
and differentiate in a transverse direction. The resulting inner
products give a bound incompatible with the growth of \(G\).

\begin{proof}[Proof of Theorem~\ref{thm:main}(ii)]
Fix \(n\ge2\), write \(H=H_n\) and \(Q(z)=Q_n(z)=\sum_{j=1}^n z_j^2\),
and put \(G(k)=-H(-k^2)\), \(V=G'\). The metric
\(g_n=\partial\bar\partial H(4|\Re z|^2)\) is real analytic on the
convex tube \(\Omega_{R_n}=\{z\in\mathbb C^n:4|\Re z|^2<R_n\}\).
Suppose that a nonempty open subset of \((\Omega_{R_n},\mu g_n)\),
\(\mu>0\), admits a K\"ahler immersion into \(\mathbb{CH}^N_1\).
Calabi's local criterion and rigidity theorem are Theorems~8 and~9
of \cite[Ch.~4]{Calabi53}. Theorems~10 and~11 propagate
\((-1)\)-resolvability at fixed rank and globalize the immersion on the
simply connected tube, giving \(f:\Omega_{R_n}\to\mathbb{CH}^N_1\).
At countably infinite rank the centered Gram kernel has diagonal
\(1-e^{-\mu D_q(z)}\), where \(D_q\) is the diastasis of
\(g_n\) centered at \(q\). The diagonal Taylor coefficients of the
polarized kernel are the squared norms of the vector Taylor
coefficients, so Cauchy's estimates give convergence in Hilbert norm
on smaller polydisks. By a ball isometry take \(f(0)=0\).

The polarized diastasis of \(g_n\) at zero is
\[
 D(z,\bar w)=H(Q(z+\bar w))-H(Q(z))-H(Q(\bar w)).
\]
Indeed, subtracting the pure terms from the polarized potential leaves
the diastasis since \(H(0)=0\). Doing the same for the pullback of the
ball potential gives, near \((0,0)\),
\[
 1-\langle f(w),f(z)\rangle=\exp(-\mu D(z,\bar w)).
\]
Set \(p_r=(ir,0,\ldots,0)\) and \(T(r)=e^{\mu G(r)}\partial_{z_2}f(p_r)\)
for \(r\in\mathbb R\). For \(r,s\) near
zero put \(d=r-s\). At \(z=p_r,w=p_s\) both first transverse
derivatives of \(D\) vanish, while
\(\partial_{z_2}\partial_{\bar w_2}D=2H'(-d^2)\).
Since \(D(p_r,\bar p_s)=G(r)+G(s)-G(d)\), mixed differentiation gives
\[
 \langle T(s),T(r)\rangle
     =2\mu H'(-d^2)e^{\mu G(d)} .
\]
Both sides are real analytic on \(\mathbb R^2\): the left by
holomorphy of \(f\), and the right by the real-axis continuation of
the normalized solution. Hence this identity holds for all \(r,s\).

The diagonal gives \(\|T(r)\|^2=2\mu H'(0)=\mu\). Cauchy--Schwarz with
\(r=x>0\) and \(s=0\), together with \(V(x)=G'(x)=2xH'(-x^2)\),
therefore yields
\[
              \frac{|V(x)|}{x}\,e^{\mu G(x)}\le 1 .
\]
Fix \(x_0>0\). By Lemma~\ref{lem:real}, \(V(x)\ge V(x_0)>0\) for
\(x\ge x_0\), so \(G(x)\ge G(x_0)+(x-x_0)V(x_0)\).
The left side therefore tends to infinity for every \(\mu>0\),
contradicting the displayed bound.
\end{proof}

The dimension restriction is necessary: in dimension one the normalized
solution is \(Y(r)=-2\log\cos(r/\sqrt2)\), and
\(f(z)=\sqrt2\tan(z/\sqrt2)\) realizes the metric in
\(\mathbb{CH}^1_{1/2}\), since
\(1-|f(z)|^2/2=\cos((z+\bar z)/\sqrt2)/|\cos(z/\sqrt2)|^2\).

\section{Projective targets}\label{sec:projective}

\begin{proof}[Proof of Corollary~\ref{cor:projective}]
Use the Fubini--Study potential \(\log(1+\|Z\|^2)\).
The flat-to-projective construction is due to Bochner
\cite[Theorem~14]{Bochner}; see also \cite[Ch.~5]{Calabi53}.
For \(1\le n\le9\), let \(F=F_n\) be the proper flat embedding from
Theorem~\ref{thm:main}(i). For \(t>0\), define a lift to the Hilbert
direct sum of the symmetric tensor powers of the flat target by
\[
 E_t(z)=\bigoplus_{m\ge0}\frac{t^{m/2}F(z)^{\otimes m}}{\sqrt{m!}}.
\]
The exponential series gives locally uniform convergence in norm and
\(\langle E_t(w),E_t(z)\rangle=\exp(t\langle F(w),F(z)\rangle)\).
The degree-zero component is one. The logarithm of the squared norm is
\(t\|F(z)\|^2\), so the projective map induces \(tg_n\). Moreover,
\[
 \frac{|\langle E_t(w),E_t(z)\rangle|}{\|E_t(w)\|\|E_t(z)\|}
      =\exp\!\left(-\tfrac t2\|F(w)-F(z)\|^2\right).
\]
Thus the rays agree only when \(z=w\). If a sequence of rays converges,
the normalized absolute inner products tend to one along pairs in
its tail, so the flat images are Cauchy. Since \(F\) is a closed
embedding, the preimages converge in the tube. This gives a closed
projective embedding and, by compactness tested on sequences, properness.

For the finite-dimensional assertion, suppose that a nonempty open
subset of \((\Omega_{R_n},cg_n)\), with \(n\ge1\) and \(c>0\), admits a
K\"ahler immersion into \(\mathbb{CP}^N\) with \(N<\infty\). The source
is real analytic and the tube is simply connected. Calabi's
propagation and globalization theorems therefore give a global
immersion \(f:\Omega_{R_n}\to\mathbb{CP}^N\)
\cite[Theorems~10--11]{Calabi53}.

For projective points define the squared overlap
\[
 P([u],[v])=\frac{|\langle u,v\rangle|^2}{\|u\|^2\|v\|^2}.
\]
It is independent of the lifts and real analytic on the whole
product of projective spaces. Near the diagonal it equals the
exponential of the negative Fubini--Study diastasis in the
normalization \(\log(1+\|Z\|^2)\).

Write \(p_s=is e_1\) and \(G_n(r)=-H_n(-r^2)\).
Heredity of the diastasis gives, for \(s,t\) near zero,
\[
 P(f(p_s),f(p_t))=e^{-2cG_n(s-t)}.
\]
Indeed, in the diastasis of \(cg_n\) the two diagonal terms vanish
and each mixed term is \(cH_n(-(s-t)^2)\). By
Lemma~\ref{lem:real}, \(G_n\) is even and real analytic on
\(\mathbb R\). Both sides are real analytic on \(\mathbb R^2\),
so the identity holds for all \(s,t\). For distinct positive
integers \(j,k\), strict increase of \(G_n\) on the positive ray
and \(G_n(0)=0\) imply
\[
 P(f(p_j),f(p_k))\le e^{-2cG_n(1)}<1 .
\]
By compactness of \(\mathbb{CP}^N\), some subsequence of the rays
\(f(p_j)\) converges. The overlaps of successive terms of this
subsequence tend to one by continuity of \(P\), a contradiction.

Finally, fix \(n\ge10\) and let \(D(z,\bar w)\) be the polarized
diastasis of \(g_n\) centered at the origin. By Theorem~\ref{thm:main}(i)
and Calabi's flat immersion criterion, the Taylor coefficient matrix of
\(D\) has a finite principal submatrix \(A\) and a vector \(v\) with
\(v^*Av<0\) \cite[Ch.~2]{LZ18}. Let \(A_c\) be the submatrix on the
same multi-indices for the kernel \((e^{cD}-1)/c\). The centered
diastasis has zero constant term, so each Taylor coefficient of this
kernel tends to the corresponding coefficient of \(D\) as \(c\downarrow0\).
Thus \(v^*A_cv<0\) for \(0<c<\epsilon_n\), for some \(\epsilon_n>0\).
If \(cg_n\) admitted a projective Hilbert immersion on a nonempty open
subset, Calabi's propagation theorem would give projective resolvability
at the origin. The projective criterion would then make the coefficient
matrix of \(e^{cD}-1\) positive semidefinite, contradicting the negative
quadratic form on \(cA_c\).
\end{proof}

Fix \(n\ge1\) and let \(S_n\) be the set of \(c>0\) for which
some nonempty open subset of \((\Omega_{R_n},cg_n)\) admits a K\"ahler
immersion into projective Hilbert space, with finite or countably
infinite rank allowed.
Let \(D\) denote the polarized diastasis of \(g_n\) at the origin.
By Calabi's criterion and propagation theorem
\cite[Ch.~4, Theorems~8 and~10]{Calabi53}, \(c\in S_n\) if and only if
every finite principal submatrix of the Taylor coefficient matrix of
\(e^{cD}-1\) is positive semidefinite. Since \(D\) has zero constant
term, each coefficient is a polynomial in \(c\). Each finite positivity
condition is therefore closed, and their intersection \(S_n\) is
relatively closed in \((0,\infty)\).

For \(c_1,c_2\in S_n\), choose nonvanishing holomorphic lifts
\(F_1,F_2\) of the corresponding immersions on a common neighborhood
of the origin. Since
\(\log\|F_1\otimes F_2\|^2=\log\|F_1\|^2+\log\|F_2\|^2\),
the projectivization of \(F_1\otimes F_2\) induces
\((c_1+c_2)g_n\). The Hilbert tensor product is separable, so
\(S_n+S_n\subset S_n\). For \(n\ge10\), Corollary~\ref{cor:projective}
gives \(S_n\cap(0,\epsilon_n)=\varnothing\). If \(S_n\) is nonempty
in one of these dimensions, its infimum is positive and belongs to
\(S_n\) by relative
closedness. Every positive integer multiple of this minimum belongs
to \(S_n\) by additivity. Whether \(S_n\) is nonempty for any given
\(n\ge10\) remains open.

\begin{remark}\label{rem:projective-salis}
The local finite-dimensional conclusion of
Corollary~\ref{cor:projective} also follows from Salis's theorem
\cite[Theorem~1.1]{Salis26}. A connected K\"ahler--Einstein manifold
that admits a local finite-dimensional projective immersion and has
a nonzero local real-holomorphic Killing field has positive Einstein
constant. On Calabi's tube, the imaginary translations
\(z\mapsto z+it e_1\) generate such a field for every \(cg_n\), while
\(\operatorname{Ric}(cg_n)=-c^{-1}(cg_n)\).
Hulin's earlier positivity theorem concerns compact K\"ahler--Einstein
submanifolds of finite-dimensional projective space \cite{Hulin}.
\end{remark}

\section[Bisectional curvature in dimensions two through nine]{Bisectional curvature in dimensions two through nine}\label{sec:curvature}

\begin{corollary}\label{cor:curvature}
Let \(2\le n\le9\).
At every \(z\in\Omega_{R_n}\), the second fundamental form of the embedding
\(F_n\) in \eqref{eq:map} is
injective as a map from \(\operatorname{Sym}^2 T_z^{1,0}\Omega_{R_n}\)
to the complex normal space. In the convention in which complex
projective space has positive holomorphic bisectional curvature, \(g_n\) has
strictly negative holomorphic bisectional curvature on every pair of nonzero
complex tangent vectors. The normalized bisectional curvatures
\(R(X,\bar X,Y,\bar Y)/(|X|^2|Y|^2)\) are
bounded between two strictly negative constants depending only on \(n\).
In each of these dimensions the tube gives a counterexample to the
flat rigidity conjecture of Loi and Zedda.
\end{corollary}

\begin{proof}
Fix \(n\) in the stated range and write \(F=F_n\), \(g=g_n\),
\(H=H_n\) and \(R=R_n\).
Represent a symmetric tensor by its complex symmetric matrix \(B\)
in the tube coordinates. Its second fundamental form is the normal
projection of \(d^2F_z(B)\). Write \(E=e^{s\theta\cdot z}\).
Differentiation of \eqref{eq:map} on bounded intervals of \(s\) gives
\[
 d^2F_z(B)(s,\theta)=\sqrt n\,sE\,\theta^{\mathsf T}B\theta,
 \qquad dF_z(w)(s,\theta)=\sqrt n\,E\,\theta\cdot w .
\]
If the normal projection vanishes, then \(d^2F_z(B)=dF_z(w)\) for
some \(w\). Cancelling \(\sqrt n E\) gives, for \(\lambda\)-almost
every \(s>0\),
\[
 s\,\theta^{\mathsf T}B\theta=\theta\cdot w
 \qquad(\theta\in S^{n-1}),
\]
first for almost every \(\theta\) and then on the entire sphere by
continuity. The recurrence \eqref{eq:coeff} gives \(p_1=1/[2(n+2)]\).
By \eqref{eq:radial-moments}, the radius law therefore satisfies
\(\int s^2\,d\lambda(s)=2(n+2)p_1=1\). Thus we may fix a positive \(s\)
for which the identity holds.
The left side is even in \(\theta\) and the right
side is odd, so both vanish. By homogeneity the quadratic form vanishes on \(\mathbb R^n\);
polarization gives \(B=0\).

In the stated sign convention the flat K\"ahler Gauss equation gives
\[
 R_g(u,\bar u,v,\bar v)=-\|\mathrm{II}_z(u\odot v)\|^2 ,
\]
where \(u\odot v=(u\otimes v+v\otimes u)/2\). This tensor is nonzero
whenever \(u,v\ne0\), so injectivity gives the strict inequality.

For the uniform bounds we use the tube case of Gontard's boundary
theorem \cite[Corollary~1.3 and proof of Theorem~1.2, \S4.2]{Gontard}.
The real base \(B_{\sqrt R/2}(0)\subset\mathbb R^n\) is convex and,
being bounded, contains no complete real affine line. The defining
function \(\rho-R\), with \(\rho=4|\Re z|^2\), has Levi matrix \(2I\), and the finite boundary is
smooth and strictly pseudoconvex. The metric \(\widetilde g=g/(n+1)\)
is complete by Calabi's theorem~\cite{Calabi75}, and its potential
\(u=(H(\rho)-n\log(n+1))/(n+1)\) satisfies
\[
 \det(u_{j\bar k})=\frac{e^{H(\rho)}}{(n+1)^n}=e^{(n+1)u}.
\]
By the positive-axis estimate in Section~\ref{sec:real},
\(u\to+\infty\) at each finite boundary point.

Write
\(\operatorname{Bis}_g(X,Y)=R_g(X,\bar X,Y,\bar Y)/
(\lvert X\rvert_g^2\lvert Y\rvert_g^2)\).
Gontard's bisectional estimate for \(\widetilde g\), rescaled to
\(g\), gives
\[
 \operatorname{Bis}_g(X,Y)
 =-\frac1{n+1}\left(1+
 \frac{\lvert\langle X,Y\rangle_g\rvert^2}{\lvert X\rvert_g^2\lvert Y\rvert_g^2}
 \right)+o(1)
 \qquad \text{as }z\to p_*=(\sqrt R/2)e_1,
\]
uniformly over nonzero tangent directions \(X,Y\) at \(z\). In
particular the holomorphic sectional curvature tends to \(-2/(n+1)\)
for \(g\) and \(-2\) for \(\widetilde g\). The model bisectional values
for \(g\) lie in \([-2/(n+1),-1/(n+1)]\), giving uniform negative bounds
near \(p_*\).
Rotations of the base and imaginary translations are
isometries and carry every point to the real radial segment. Away
from its boundary endpoint that segment is compact, as is the bundle
of pairs of unit tangent vectors over it. Strict negativity and
continuity give the required bounds there as well.

The tube is complete and has negative Ricci curvature, and
Theorem~\ref{thm:main}(i) gives its flat embedding.
A flat factor would give tangent directions of zero Ricci curvature.
A product of two or more positive-dimensional complex hyperbolic factors
has zero bisectional curvature on vectors tangent to distinct factors.
A single rescaled complex hyperbolic factor is excluded by
Theorem~\ref{thm:main}(ii). This proves the assertion about the conjecture
\cite[Conjecture~4.1]{LZ18}.
\end{proof}

In dimension one the explicit disk metric has constant
holomorphic sectional curvature \(-1\) in this normalization, since
\(\operatorname{Ric}(g_1)=-g_1\).

\appendix

\section{The inverse of the radial derivative on the surface}\label{sec:inverse}

In Appendices~\ref{sec:inverse}--\ref{sec:quadrature} we work in complex
dimension two and suppress its subscript. The next three appendices
prove Theorem~\ref{thm:positive}.

By Lemma~\ref{lem:real}, \(V\) has a real inverse \(r\) on
\([0,a)\), with \(r(0)=0\) and \(r'(0)=1\). We shall continue \(r\)
to the first quadrant and determine its image. Two measures enter the
argument. The first represents the logarithmic derivative \(vr'(v)/r(v)\)
and determines the argument of \(r\); the second represents \(r'(v)\)
and determines the height of the boundary.

\subsection{The logarithmic representation}

In the variable \(z=v^2/\alpha\), \(\alpha=a^2\), write
\[
 S(z)=\frac{r(v)}v,\qquad A(z)=V'(r(v)),\qquad
 P(z)=1-S(z)A(z),\qquad C(z)=\frac1{1-P(z)} .
\]
Since the normalized inverse germ is odd, all four functions are
analytic in \(z\) at zero. On the real interval, \(C(z)=vr'(v)/r(v)\).
Integrating \((k^2e^{-G})'=2ke^{-G}-k^2Ve^{-G}\) from zero to
\(r(v)\) and using \(ke^{-G}\,dk=u\,du\), where \(u=V(k)\), gives
\[
 r(v)vA(z)=v^2-\int_0^v r(u)u^2\,du .
\]
Substitution of \(u=v\sqrt t\) yields the first of the two identities
\begin{equation}\label{eq:inverse-picard}
 P(z)=\frac{\alpha z}{2}\int_0^1 tS(tz)\,dt,\qquad
 2z(\log S)'(z)=C(z)-1,\qquad S(0)=C(0)=1 .
\end{equation}
On \(0<z<1\) the integral is positive and \(1-P=SA>0\).
Thus \(0<P<1\), and the second identity shows that \(S\) is strictly
increasing from \(1\).

We use Theorem~1 of Liu and Pego \cite{LP}: the transforms
\(\int_{[0,1]}(1-tz)^{-1}\,d\mu(t)\) of finite positive measures are
exactly the Pick functions analytic and nonnegative on \((-\infty,1)\).
A Pick function is holomorphic with nonnegative imaginary part in the
upper half-plane. The Taylor coefficients of this integral are the Hausdorff moments
of \(\mu\). Its value at zero is the mass of \(\mu\).

\begin{lemma}\label{lem:inverse-log}
The real inverse determines a probability measure \(\sigma\) on
\([0,1]\) for which \(C\) and \(S\) extend to
\(\mathbb C\setminus[1,\infty)\) by
\[
 C(z)=\int_{[0,1]}\frac{d\sigma(t)}{1-tz},\qquad
 S(z)=\exp\!\left(-\frac12\int_{[0,1]}\log(1-tz)\,d\sigma(t)\right).
\]
The logarithm is the branch real on \((-\infty,1)\).
\end{lemma}

\begin{proof}
We construct the measure by Picard iteration in \eqref{eq:inverse-picard},
using the real solution as an upper bound. Start with \(U=1\).
Suppose \(U\) is the transform of a probability measure on
\([0,1]\) and \(U\le S\) on \([0,1)\). Form \(P_U\) by substituting
\(U\) for \(S\) in the first identity, and put \(C_U=(1-P_U)^{-1}\).
Then \(P_U\) is an integral of positive multiples of the kernels
\(tz/(1-stz)\), \(0<t<1,\ 0\le s\le1\). Each has positive imaginary
part in the upper half-plane and is nonpositive on the negative real
axis. On \([0,1)\), \(P_U\le P<1\). Hence \(C_U\) is Pick and positive
on \((-\infty,1)\); it is the transform of a probability \(\sigma_U\).

The second identity with \(C_U\) in place of \(C\) now gives the next
iterate:
\[
 U_+(z)=\exp\!\left(-\frac12\int_{[0,1]}\log(1-sz)\,d\sigma_U(s)\right).
\]
The imaginary part of the exponent lies in \([0,\pi/2]\) in the upper
half-plane, and \(U_+\) is positive on \((-\infty,1)\). Thus \(U_+\)
is again the transform of a probability measure on \([0,1]\). On \([0,1)\) we have
\(C_U\le C\); integration from zero gives \(U_+\le S\). Since
\(1\le S\), this proves the induction.

It remains to identify the iterates with the prescribed germ in the
limit. If \(U\) agrees with \(S\) through degree \(n\), the factor
\(z\) in \(P_U\) gives agreement of \(P_U\) with \(P\) through
degree \(n+1\). Taking the reciprocal \(1/(1-P_U)\) and integrating
the logarithmic equation preserve this agreement for \(U_+\).
The representing probabilities of the iterates have a weakly
convergent subsequence on \([0,1]\). Each moment of its limit is the
corresponding stabilized Taylor coefficient of \(S\). Its transform
therefore agrees with \(S\) near zero, and by real analyticity on
\([0,1)\). Applying the iteration once to this transform gives the
asserted \(\sigma\) and the two formulas. No complex continuation of
\(V\) was used. Both identities in \eqref{eq:inverse-picard} now hold
on the slit plane by the identity theorem: the integrals define
holomorphic functions there since \(tz\) remains in the slit plane
for \(0\le t\le1\).
\end{proof}

\subsection{The derivative and the imaginary axis}

\begin{lemma}\label{lem:inverse-derivative}
We have \(2<\alpha<8/3\). There is a probability measure \(\kappa\)
on \((0,1]\) such that, for \(0<v<a\) and throughout the first quadrant,
\[
 r'(v)=\int_{(0,1]}\frac{d\kappa(t)}{1-tv^2/\alpha},\qquad
 \kappa(\{1\})=\frac2\alpha,\qquad
 \int_{(0,1]}\frac{d\kappa(t)}t=\frac3\alpha .
\]
Moreover, the measure \(\sigma\) of Lemma~\ref{lem:inverse-log} has no
atom at zero.
\end{lemma}

\begin{proof}
To represent \(r'=1/A\), we first express \(A'\) in terms of \(S\).
Differentiating \(vA(z)=r(v)e^{-G(r(v))}\) on the real interval gives
\(\frac{d}{dv}A(v^2/\alpha)=P(z)/r(v)-v\). Set
\[
 T(z)=1-2\int_0^1 t\frac{S(tz)}{S(z)}\,dt .
\]
Since \(P(z)/(vr(v))=(1-T(z))/4\), the equation in the \(z\) variable is
\begin{equation}\label{eq:inverse-slope}
 -A'(z)=\frac{\alpha}{8}(3+T(z)),\qquad A(0)=1 .
\end{equation}

We claim that \(1+3T\) is the transform of a probability measure on \([0,1]\).
For \(\Im z>0\) and \(0<t<1\), Lemma~\ref{lem:inverse-log} expresses
the argument of \(S(tz)/S(z)\) as half the \(\sigma\)-average of
\(\arg(1-sz)-\arg(1-stz)\). This difference belongs to \((-\pi,0]\):
the two principal arguments differ by less than \(\pi\) in absolute
value, and the quotient \((1-sz)/(1-stz)\) has nonpositive imaginary
part. Thus \(\Im(S(tz)/S(z))\le0\), and \(T\) is Pick.

To control \(T\) on the negative axis, note that the logarithmic
formula gives \(S(-x)\ge(1+x)^{-1/2}\) for \(x>0\). By
\eqref{eq:inverse-picard}, \(P(-x)\le-\alpha x/(4\sqrt{1+x})\);
thus \(C(-x)\to0\), which in its integral representation says
\(\sigma(\{0\})=0\). For \(0<t<1\),
\[
 1\le\frac{S(-tx)}{S(-x)}\le t^{-1/2},\qquad
 \lim_{x\to\infty}\frac{S(-tx)}{S(-x)}=t^{-1/2}.
\]
Indeed, the ratio \((1+sx)/(1+stx)\) in its logarithm lies between
\(1\) and \(1/t\), and tends to \(1/t\) for every \(s>0\). It follows
by integration in \(t\) that \(T(-x)\ge-1/3\) and
\(T(-\infty)=1-2\int_0^1\sqrt t\,dt=-1/3\).
On \(0<z<1\), strict increase of \(S\) gives \(0<T(z)<1\).
Also \(S(1-)=\infty\) since \(r(a-)=\infty\); the ratios in the
integral for \(T\) are bounded by one and tend to zero for \(t<1\).
Thus \(T(1-)=1\). These real bounds and \(T(0)=0\) prove the claim
by the Hausdorff criterion.

The right-hand side of \eqref{eq:inverse-slope} is a positive linear
combination of \(1\) and \(1+3T\). Its primitive \(1-A\), vanishing at
zero, has positive imaginary part in the upper half-plane: the primitive
of a Hausdorff kernel is \(-t^{-1}\log(1-tz)\) for \(t>0\), and \(z\)
for \(t=0\). On the negative axis \(A\ge1\), and on \([0,1)\) the
real equation gives \(A>0\). Hence \(1/A\) is the transform of a probability measure
\(\kappa\) on \([0,1]\). Its equality with
\(r'(v)\), initially on the real interval, extends to the quadrant
where \(r(v)=vS(v^2/\alpha)\).

As \(v\uparrow a\), \(A=r(v)e^{-G(r(v))}/v\to0\) by
Lemma~\ref{lem:real}. Integration of \eqref{eq:inverse-slope} on
\((0,1)\), where \(0<T<1\), gives \(3\alpha/8<1<\alpha/2\).
The two endpoint limits of \(T\) give, respectively,
\[
 \lim_{x\to\infty}\frac{A(-x)}x=\frac{\alpha}{3},\qquad
 \lim_{z\uparrow1}\frac{A(z)}{1-z}=-A'(1-)=\frac{\alpha}{2}.
\]
In the transform of \(1/A\), the kernels for \(x/A(-x)\) increase to
\(1/t\) (to infinity at \(t=0\)), while those for \((1-z)/A(z)\)
are bounded by one and tend to the indicator of \(\{1\}\).
This proves both identities for \(\kappa\); in particular it has no
atom at zero and has positive mass below one.
\end{proof}

Integration of the derivative representation from zero gives
\begin{equation}\label{eq:inverse-primitive}
 r(v)=a\int_{(0,1]}\frac{\arctanh(\sqrt t\,v/a)}{\sqrt t}\,d\kappa(t)
\end{equation}
with the branch continued from zero. On the imaginary axis this reads
\[
 r(iw)=ia\int_{(0,1]}\frac{\arctan(w\sqrt t/a)}{\sqrt t}\,d\kappa(t),
 \qquad
 r'(iw)=\int_{(0,1]}\frac{d\kappa(t)}{1+tw^2/\alpha}>0
 \quad(w>0).
\]
Consequently \(r\) maps this half-axis increasingly onto the open
segment from \(0\) to \(ih\), where
\[
 h=\frac{\pi a}{2}\int_{(0,1]}t^{-1/2}\,d\kappa(t),\qquad
 \frac{\pi}{a}<h<\frac{\pi\sqrt3}{2}.
\]
The atom at one contributes \(\pi/a\) and the remaining mass contributes
strictly more than zero. Cauchy--Schwarz with the inverse moment of
Lemma~\ref{lem:inverse-derivative} gives the strict upper bound, since
\(t^{-1/2}\) is not constant under \(\kappa\). Since \(r'(iw)>0\),
its local inverses continue \(V\) up this segment with \(V(r(iw))=iw\).
Thus \(V\) is unbounded as its argument tends to \(ih\) along the
segment, and \(h\) is the first singular height
on the positive imaginary axis. More precisely,
\begin{equation}\label{eq:inverse-axis-limits}
 \lim_{w\to\infty}w^2r'(iw)=3,\qquad
 \lim_{w\to\infty}w\bigl(h-\Im r(iw)\bigr)=3 .
\end{equation}
For the first limit use monotone convergence and
\(\alpha\int t^{-1}\,d\kappa(t)=3\); for the second, integrate
\(r'(is)=(3+o(1))/s^2\) from \(s=w\) to infinity.

\subsection{Boundary values on the upper side of the cut}

In the open first quadrant \(v^2\) has positive imaginary part.
So does \((1-tv^2/\alpha)^{-1}\) for every \(t>0\), and hence
\(\Im r'(v)>0\) by Lemma~\ref{lem:inverse-derivative}. The difference
quotient of \(r\) at two distinct points is the average of \(r'\) on
their joining segment, which stays in the quadrant. It too has positive
imaginary part, so \(r\) is conformal onto its image.

If \(\theta=\arg v\) there, then \(2\theta-\pi<\arg(1-tv^2/\alpha)<0\)
for \(t>0\). The logarithmic representation and \(\sigma(\{0\})=0\)
give \(\theta<\arg r(v)<\pi/2\). To identify the image we need boundary
values at every \(v>a\), not just almost everywhere.

\begin{lemma}\label{lem:inverse-bank-angle}
The branch of \(r\) from the first quadrant continues holomorphically
across each real \(v>a\), with nonzero derivative there. Writing
\(r_+(v)\) for its upper boundary value, the angle
\[
 \arg r_+(v)=\frac{\pi}{2}\,\sigma\bigl((\alpha/v^2,1]\bigr)
\]
increases strictly from zero to \(\pi/2\).
\end{lemma}

\begin{proof}
The support of \(\sigma\) reaches one, since otherwise the logarithmic
representation would keep \(S(1-)\) finite. There is, however, no
atom at one. Indeed, the real tail estimate of Lemma~\ref{lem:real}
gives \(r(v)=O(1+|\log(a-v)|)\) as \(v\uparrow a\), and hence
\(S(z)=O(1+|\log(1-z)|)\) as \(z\uparrow1\). An atom of mass \(d>0\)
would instead give \(S(z)\ge(1-z)^{-d/2}\).

Approach the cut in the \(z\)-plane from above. By Jensen's inequality,
for \(u\ge0\) and \(\epsilon>0\),
\[
 |S(u+i\epsilon)|\le B(u):=\int_{[0,1]}|1-tu|^{-1/2}\,d\sigma(t).
\]
On each bounded interval of \(u\), small \(t\) give a bounded
integrand; for \(t\) bounded away from zero, the integrals in \(u\)
of \(t^{-1/2}|u-1/t|^{-1/2}\) are uniformly bounded. Thus \(B\) is
locally integrable. At every \(u>1\) where \(B(u)<\infty\), this
bound also controls the logarithmic singularity and excludes an atom
at \(1/u\). Dominated convergence in the logarithm gives a finite
nonzero \(S_+(u)\) with argument \(\pi\sigma((1/u,1])/2\).
In particular \(\Im S_+(u)>0\) for almost every \(u>1\).

To obtain values at every point, use the primitive
\[
 zP(z)=\frac{\alpha}{2}\int_0^z sS(s)\,ds .
\]
Integrate horizontally from \(i\epsilon\) to \(u+i\epsilon\).
The initial segment from zero to \(i\epsilon\) contributes \(o(1)\),
and the local \(L^1\) bound gives uniform convergence of the horizontal
primitives on bounded intervals of \(u\). Hence \(P_+\) is continuous
on \((1,\infty)\). The imaginary part of \(uP_+(u)\) is
\((\alpha/2)\int_1^u s\Im S_+(s)\,ds>0\) for every \(u>1\).
Thus \(C\) has finite continuous upper values with \(\Im C_+>0\).

On each compact subinterval of \((1,\infty)\), the logarithmic
derivative \((C-1)/(2z)\) is now bounded up to the cut. Integration
from a point \(u_0\) of the subinterval with \(B(u_0)<\infty\), where
the upper value of \(\log S\) was obtained above,
gives continuous upper values of \(\log S\), hence nonzero values of
\(S_+\). At these data the holomorphic system
\[
 P'=\frac{\alpha}{2}S-\frac{P}{z},\qquad
 S'=\frac{SP}{2z(1-P)}
\]
is regular. Fix \(u>1\). On the segment \(z=u+is\) the upper branch
and the right-hand side extend continuously to \(s=0\). Passing to
the limit at the lower endpoint in the integral equation gives the
initial data \((P_+(u),S_+(u))\). By uniqueness along the segment,
the holomorphic solution with these data agrees there with the upper
branch, hence on the upper half-disk by the identity theorem. This
extends the upper branch across \(u\), without identifying it with the lower branch.

Finally \(C(1/\xi)/\xi=\int_{[0,1]}(\xi-t)^{-1}\,d\sigma(t)\).
Stieltjes inversion from \(\Im\xi<0\) gives the density
\(\Im C_+(1/t)/(\pi t)>0\) on \((0,1)\), with no singular part
there because the boundary values are continuous on compact
subintervals. The density is real analytic by the continuation just
proved. The angle formula, already obtained almost everywhere, now
holds everywhere by continuity. Its strict increase follows from the
positive density and its endpoint limits from the absence of both
endpoint atoms. Lastly \(r'_+(v)=r_+(v)C_+(v^2/\alpha)/v\ne0\);
thus every finite point of the bank has a local inverse.
\end{proof}

The angle orders the boundary points. To see that their real parts
also order them, we return to the differential equation.

\begin{lemma}\label{lem:bank}
The inverse \(r\) maps the open first quadrant conformally onto
\[
 \{x+iy:x>0,\ 0<y<\gamma(x)\}.
\]
It is given by \eqref{eq:inverse-primitive}, with
\(\kappa(\{1\})=2/\alpha\). On the imaginary axis \(r'(iw)>0\)
for \(w>0\), and the approach to \(ih\) satisfies
\eqref{eq:inverse-axis-limits}.
The upper bank \(r_+(v)=X(v)+iY(v)\), \(a<v<\infty\), is a regular
real analytic parametrization of the graph of \(\gamma\), with
\[
 X'(v)<0,\qquad Y'(v)>0,\qquad
 \gamma(X(v))=Y(v)=\frac{\pi a}{2}
       \int_{((a/v)^2,1]}\frac{d\kappa(t)}{\sqrt t}.
\]
As \(v\) runs from \(a\) to infinity, \(X\) decreases from infinity to
zero and \(Y\) increases from \(\pi/a\) to \(h\). In particular
\(\gamma\) is strictly decreasing, and at every bank point
\[
 v(h-Y(v))\le\frac{\pi}{2},\qquad vY(v)>\pi .
\]
\end{lemma}

\begin{proof}
Set \(E(v)=v/(r(v)r'(v))\). On \(0<v<a\) the real equation gives
\(E(v)=e^{-G(r(v))}\), whence \(E'(v)=-v^2/r(v)\).
The differential identity continues to the quadrant and its upper bank.
As \(v\to a\) from the quadrant, the atom at one in
\eqref{eq:inverse-primitive} contributes
\((2/a)\arctanh(v/a)\), whose real part tends to infinity. All other
terms have nonnegative real part, so \(\Re r(v)\to+\infty\).
In particular \(E'\) is bounded near \(a\); hence \(E\) has the same
limit there as on the inner real interval, namely zero. It follows that
\[
 -E_+(v)=\int_a^v\frac{u^2}{r_+(u)}\,du .
\]
For \(\theta=\arg r_+(v)\), all integrands with \(a<u<v\) have
arguments strictly between \(-\theta\) and zero by
Lemma~\ref{lem:inverse-bank-angle}. Their integral therefore equals
\(b e^{-i\psi}\) with \(b>0\) and \(0<\psi<\theta<\pi/2\). Consequently
\[
 r'_+(v)=-\frac{v}{b|r_+(v)|}e^{-i(\theta-\psi)} ,
\]
which gives both strict derivative signs.

For \(p=a/v\), the measure \(\kappa\) has no atom at \(p^2\): such
an atom in \eqref{eq:inverse-primitive} would force the real part to
diverge at this finite regular bank point, without cancellation.
The imaginary part of \(\arctanh(\sqrt t\,v/a)\) on approach from
the quadrant is bounded by \(\pi/2\), with limit zero for \(t<p^2\)
and \(\pi/2\) for \(t>p^2\). Since \(t^{-1/2}\) is integrable,
this gives the stated formula for \(Y\). At \(a+\) only the unit atom
contributes to the limit, giving \(\pi/a\); at infinity the limit is
\(h\). In particular \(vY(v)>\pi\). Subtracting the bank height from
the axial height gives the exact deficit
\[
 v(h-Y(v))=\frac{\pi av}{2}\int_{(0,p^2)}t^{-1/2}\,d\kappa(t)
 \le\frac{\pi\alpha}{2}\int_{(0,1)}t^{-1}\,d\kappa(t)
 =\frac{\pi}{2}.
\]
Here \(\sqrt t\le p=a/v\) on the interval of integration; the last
equality subtracts the unit atom from the inverse moment. The limits
of \(X(v)=Y(v)\cot(\arg r_+(v))\) are infinity and zero by
Lemma~\ref{lem:inverse-bank-angle}. Thus the bank is the claimed graph.

It remains to check that the image fills the region under the graph.
For an unrestricted approach to infinity in the quadrant,
\eqref{eq:inverse-primitive} gives \(\Im r(v)\to h\) by the same
domination. For fixed \(t>0\),
\(\arg(1-tv^2/\alpha)-(2\arg v-\pi)\to0\) uniformly in \(\arg v\):
after division by \(-tv^2/\alpha\) the remaining factor tends
uniformly to one. The differences of arguments are bounded by \(\pi\).
Since \(\sigma(\{0\})=0\), the logarithmic representation then gives
\(\arg r(v)\to\pi/2\), so \(r(v)\to ih\).

The boundary correspondence is now continuous and one-to-one on the
Riemann sphere: \([0,a)\) maps to \([0,\infty)\), \(a\) to infinity,
the upper bank to the graph, and the imaginary half-axis to the
segment ending at \(ih=r(\infty)\). These arcs form a Jordan curve.
Compose with the M\"obius maps \(v\mapsto1/(v+1)\) on the
quadrant and \(w\mapsto1/(w+1)\) on the target; the second is legitimate
because \(\Re r>0\) on the quadrant, each \(\arctanh(\sqrt t\,v/a)\) in
\eqref{eq:inverse-primitive} having positive real part. Both curves become
bounded Jordan curves. The argument principle gives one preimage
for points inside the bounded target curve and none outside, so
the image is its interior. Since \(r'>0\) on \((0,a)\), the image lies
locally above the positive real ray, which selects the subgraph.
\end{proof}
\section{Continuation to the critical height}\label{sec:continuation}

\begin{figure}[htb]
\centering
\begin{tikzpicture}[x=1cm,y=1cm,>=stealth,font=\small]
 \fill[black!6] (0,0)--(0,3.0)
    .. controls (0.75,2.837) and (1.24,2.567) .. (2.65,2.431)
    .. controls (3.94,2.308) and (5.0,2.29) .. (6.0,2.28)--(6.0,0)--cycle;
 \draw[->] (0,0)--(6.58,0) node[right] {\(\Re k\)};
 \draw[->] (0,0)--(0,3.51) node[above] {\(\Im k\)};
 \draw[dashed] (0,3.0)--(6.0,3.0);
 \draw[dotted] (0,2.24)--(6.0,2.24);
 \draw[thick] (0,3.0)
    .. controls (0.75,2.837) and (1.24,2.567) .. (2.65,2.431)
    .. controls (3.94,2.308) and (5.0,2.29) .. (6.0,2.28);
 \draw[->,thick] (2.65,2.431)--(2.65,3.0);
 \fill (2.65,2.431) circle (1.5pt);
 \draw[fill=white] (0,3.0) circle (2pt);
 \node[left] at (0,3.0) {\(ih\)};
 \node[left] at (0,2.24) {\(ih_{\mathrm{low}}\)};
 \node[above right] at (2.65,3.0) {\(x+ih\)};
 \node[right] at (2.72,2.66) {\(b=r_+(v)\)};
 \node at (3.05,1.1) {image of the first quadrant under \(r\)};
\end{tikzpicture}
 \caption{In the shaded region \(V\) is given by inversion. Its value on
the solid curve is real. The arrow continues \(V\) through that curve
to the critical height without meeting the singular point \(ih\).
The diagram is schematic.}\label{fig:strip}
\end{figure}
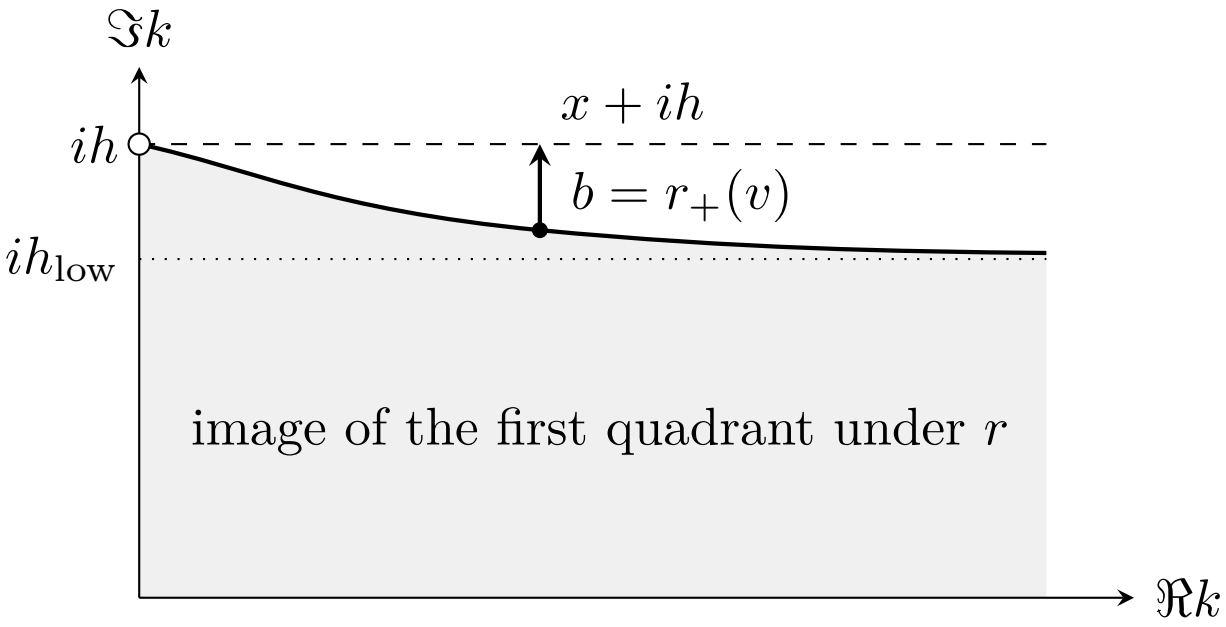

Let \(a=V(+\infty)\), let \(ih\) be the upper endpoint of the
imaginary-axis image of \(r=V^{-1}\), and put \(h_{\mathrm{low}}=\pi/a\).
In the first quadrant, Lemma~\ref{lem:bank} gives \(V\) below the
graph \(y=\gamma(x)\). On the graph itself, \(b=r_+(v)\) has positive
real value \(V(b)=v>a\). To reach the line \(\Im k=h\), we continue
vertically from each such \(b\) (Figure~\ref{fig:strip}). We shall prove that \(\Im V^2<0\) at every point of the segment
above \(b\). Since \(V(b)>0\), this inequality keeps \(V\) in the
fourth quadrant and allows us to continue the solution to height \(h\).

\begin{lemma}\label{lem:edge-crossing}
Let \(b=x+iY=r_+(v)\) with \(v>a\). The branch with \(V(b)=v\)
continues holomorphically along the vertical segment from \(b\) to
\(x+ih\), including its endpoint. Except at \(b\), its values there
have positive real part and negative imaginary part.
\end{lemma}

\begin{proof}
Use the scaled height \(\tau\) given by \(k=b+i\tau/v\).
Lemma~\ref{lem:bank} gives
\[
  0\le\tau\le T:=v(h-Y)\le\pi/2,\qquad vY>vh_{\mathrm{low}}>\pi .
\]
We first bound the size and direction of the initial tangent.
Write \(A(v)=1/r'(v)\), continuing the value \(V'(r(v))\) to
the bank. On the image of the quadrant set \(E(k)=V(k)V'(k)/k\);
the identity \(E'=-VE\) follows from \eqref{eq:real} by analytic
continuation. In particular \(E\) is regular and nonzero at \(b\), and
one can choose \(G\) locally there with \(G'=V\) and \(E=e^{-G}\).
Differentiating \(vA=r e^{-G(r)}\)
and using \(r'=1/A\) gives
\[
                    (vA)'=v/r-v^2 .
\]
The integration constant is \(\lim_{v\to a}vA(v)\); it is zero, and
this limit is the same along the bank as on \((0,a)\). Indeed, the
proof of Lemma~\ref{lem:bank} shows that \(\Re r(v)\to+\infty\)
as \(v\to a\) in the quadrant. Hence \((vA)'\) is bounded in a small
upper half-disk about \(a\). Integration along short arcs there gives
the same limit of \(vA\) as on \((0,a)\), where
\(r e^{-G(r)}\to0\) since \(r\to+\infty\) and \(G'\to a>0\).
Thus, with \(p=a/v\),
\[
 C_b:=-\frac{A(v)}{v^2}
   =\frac{1-p^3}{3}-\frac{1}{v^3}\int_a^v\frac{u}{r_+(u)}\,du .
\]
For a bank point \(X+iY\), we have \(Y>h_{\mathrm{low}}\) and
\(X^2+Y^2\ge 2XY\). Thus the real part of its reciprocal lies in
\((0,1/(2h_{\mathrm{low}})]\), and the negative imaginary part in \((0,1/h_{\mathrm{low}}]\).
Integrating these bounds gives
\[
 \frac{1-p^3}{3}-\frac{1-p^2}{4vh_{\mathrm{low}}}\le\Re C_b\le\frac{1-p^3}{3},
 \qquad 0<\Im C_b\le\frac{1-p^2}{2vh_{\mathrm{low}}}.
\]
Since \(1-p^2\le 1-p^3\) and \(vh_{\mathrm{low}}>\pi>3\), we have \(\Re C_b>0\).
For \(\varphi=\arg C_b\) it follows that
\[
  0<\tan\varphi\le\frac{6}{4\pi-3}<\frac23,\qquad
  |C_b|^2\le\frac19+\frac{1}{4\pi^2}<\frac5{36}<\left(\frac38\right)^2 .
\]

Set \(U(\tau)=V(k)/v\) and \(K(\tau)=k/b\). Along the segment,
\(dG/d\tau=iU\) and \(b e^{-G(b)}=vA(v)\). Integrating
\((V^2)'=2k e^{-G}\) therefore gives
\begin{equation}\label{eq:edge-turn}
 U(\tau)^2=1-2iC_b\int_0^\tau K(u)
                  \exp\!\left(-i\int_0^u U(w)\,dw\right)du .
\end{equation}
At \(\tau=0\), \(U=1\) and \(\Im (U^2)'=-2\Re C_b<0\). On the initial
interval where \(\Im U^2<0\), continuity keeps \(U\) in the fourth
quadrant. Write the exponential in~\eqref{eq:edge-turn} as
\(D(u)e^{-i\theta(u)}\), where
\[
 D(u)=\exp\!\left(\int_0^u\Im U(w)\,dw\right),\qquad
 \theta(u)=\int_0^u\Re U(w)\,dw .
\]
Here \(D\) decreases from one. Since
\(|K(u)|\le 1+u/(v|b|)\le 1+u/\pi\), the integral gives
\[
 |U(\tau)|^2\le 1+\tfrac34\bigl(\tau+\tau^2/(2\pi)\bigr)
         \le 1+15\pi/32<(8/5)^2 .
\]
The last inequality uses \(\pi<22/7\). Thus
\(0\le\theta(u)\le Lu\le4\pi/5\), with \(L=8/5\).

We next estimate the integral in \eqref{eq:edge-turn} to prove that
\(\Im U^2\) stays negative. Put \(B=e^{i\varphi}K\) and \(g(u)=\Re(B(u)e^{-i\theta(u)})\).
Since \(K=1+iu/(vb)\), we have \(\Re K\ge1\),
\(0\le\Im K=ux/(v|b|^2)\le u/(2vY)\le1/4\), and \(|K|\le3/2\).
In particular \(\Im B\ge0\), and \(\tan\varphi<2/3\) gives
\[
 \frac23<\frac{5}{2\sqrt{13}}
       \le\cos\varphi-\tfrac14\sin\varphi\le\Re B\le\frac32 .
\]
The second inequality, in fact strict, holds because
\(\varphi\mapsto\cos\varphi-\frac14\sin\varphi\) decreases on \([0,\pi/2]\) and
equals \(5/(2\sqrt{13})\) where \(\tan\varphi=2/3\).
In \(g=\Re B\cos\theta+\Im B\sin\theta\) the second term is
nonnegative. As \(\cos\theta\ge\cos(Lu)\), the lower and upper bounds
on \(\Re B\) give, respectively,
\[
 g(u)\ge q(u):=
 \begin{cases}
   (2/3)\cos(Lu),& 0\le Lu\le\pi/2,\\
   (3/2)\cos(Lu),& \pi/2<Lu\le4\pi/5 .
 \end{cases}
\]
In the second case, if \(\cos\theta<0\) then
\(\Re B\cos\theta\ge\frac32\cos\theta\ge\frac32\cos(Lu)\); if
\(\cos\theta\ge0\) then \(\Re B\cos\theta\ge0>\frac32\cos(Lu)\).
The primitive of \(q\) starting at zero first increases, then
decreases, and is still positive at the greatest possible height:
\[
 L\int_0^{\pi/2}q(u)\,du
   =\tfrac23-\tfrac32\bigl(1-\sin(\pi/5)\bigr)>0 .
\]
Indeed \(\sin(\pi/5)>\sin(3/5)\ge 3/5-(3/5)^3/6>5/9\).
Hence \(J(\tau):=\int_0^\tau g(u)\,du\ge\int_0^\tau q(u)\,du>0\)
for positive \(\tau\) on the interval in question. The decreasing
weight \(D\) preserves this sign: integration by parts
in~\eqref{eq:edge-turn} gives
\[
 -\Im\bigl(U(\tau)^2\bigr)
   =2|C_b|\left(D(\tau)J(\tau)+\int_0^\tau(-D'(u))J(u)\,du\right)
   \ge 2|C_b|D(\tau)J(\tau).
\]

At any proposed first exit time \(0<\tau_*\le T\) the right side
has positive lower limit, since \(D\ge e^{-L\pi/2}\) and
\(\int_0^{\tau_*}q(u)\,du>0\). Nor can continuation stop there:
\(V=vU\) is bounded and stays away from zero near \(\tau_*\), and
\(E=e^{-G}\) satisfies \(|E(k)|=|E(b)|D(\tau)\le|E(b)|\).
The system \(V'=kE/V,\ E'=-VE\) now gives bounded derivatives,
so both functions have limits, with \(V\ne0\). The system is
holomorphic at these data and continues the germ through the endpoint,
still with \(\Im U^2<0\). This proves the assertion including \(T\).
\end{proof}

\begin{proposition}\label{prop:edge}
The radial derivative \(V\) has a single-valued holomorphic continuation to
\(\lvert\Im k\rvert<h\) and across every boundary point except \(\pm ih\).
On the upper edge, \(\Im V(x+ih)<0\) for every real \(x\ne0\).
Uniformly for \(|y|\le h\), \(V(x+iy)\to a\) as \(x\to+\infty\)
and \(V(x+iy)\to-a\) as \(x\to-\infty\). On closed lower semicircles
about \(ih\),
\[
                    V(k)=\frac{3+o(1)}{k-ih}
\]
uniformly as the radius tends to zero.
\end{proposition}

\begin{proof}
Each \(x>0\) is the abscissa of exactly one bank point by
Lemma~\ref{lem:bank}. Lemma~\ref{lem:edge-crossing} continues the
branch of \(V\) defined below the graph \(y=\gamma(x)\) from there through \(x+ih\). To see that these germs
agree for nearby abscissae, start just below the bank and cover the
vertical segment by a finite chain of overlapping disks of holomorphic
ODE existence, the last extending beyond \(x+ih\). By continuity
of the graph, nearby vertical segments pass through the same chain,
starting in the subgraph. Uniqueness on each successive overlap
identifies their continuations. On the imaginary axis below \(ih\),
the inverse germ is regular since \(r'(iw)>0\). There it agrees with
its reflection across the imaginary axis since \(r(iw)\) is imaginary.
The real germ is regular at zero, odd, and real on the real axis.
Thus the reflections \(V(-\bar k)=-\overline{V(k)}\) and
\(V(\bar k)=\overline{V(k)}\) give a single branch throughout the
strip and at its regular edge points. The first reflection preserves
the imaginary part, so the strict sign on the upper edge holds also
for \(x<0\).

For the limits at the ends, use the real-axis estimates of
Lemma~\ref{lem:real}: \(V(x)\to a\) and \(G(x)=ax+O(1)\) as
\(x\to+\infty\). Fix \(d>0\) and continue vertically from a large
real \(x\) while \(|V-a|<a/2\) and \(|\Im k|\le d\). Then
\(|G(k)-G(x)|\le 3ad/2\), so~\eqref{eq:real} gives
\[
                 |V'(k)|=O_d\bigl((1+x)e^{-ax}\bigr).
\]
Integration over length at most \(d\) keeps \(|V-a|<a/2\) strictly
for all sufficiently large \(x\); the system for \((V,E)\) is regular
through both endpoints. Taking \(d=h\) proves uniform convergence on
the right, and reflection gives the limit on the left.

It remains to pass from the axial asymptotic at \(b_0=ih\) to all
directions of approach in the closed lower semicircle. Write
\(r(iw)=b_0-i\epsilon\). The axial limits~\eqref{eq:inverse-axis-limits} give
\(w\epsilon\to3\) and \(w^2r'(iw)\to3\) as \(w\to\infty\).
Since \(V(r(iw))=iw\) and \(V'(r(iw))=1/r'(iw)\), these limits give
\[
  \bigl(\epsilon V(b_0-i\epsilon),\,
        \epsilon^2 V'(b_0-i\epsilon)\bigr)\longrightarrow (3i,3).
\]
For \(k=b_0+\epsilon z\) set \(F(z)=\epsilon V(k)\) and
\(P(z)=\epsilon^2 V'(k)\). Differentiating \(VV'=ke^{-G}\) gives
\[
 \frac{dF}{dz}=P,\qquad
 \frac{dP}{dz}=P\left(\frac{\epsilon}{b_0+\epsilon z}
                                  -F-\frac{P}{F}\right).
\]
At \(\epsilon=0\) the solution with the limiting data at \(z=-i\) is
\(F=3/z,\ P=-3/z^2\). On the closed lower unit semicircle this pair
is regular and \(F\) never vanishes. Cover each arc from \(-i\) to
\(\pm1\) by a finite chain of ODE disks avoiding zero. Holomorphic
continuous dependence gives uniform convergence on smaller disks
still covering the arc: on each overlap the converging values supply
initial data for the next disk. By uniqueness these are the rescaled
strip germs, including the regular boundary germs at \(z=\pm1\).
Hence \(zF(z)\to3\) uniformly on the closed lower semicircle, as
claimed.
\end{proof}
\section{A Fourier comparison from boundary values}\label{sec:comparison}

We now pass from the sign on the upper edge of a strip to positivity
of a radial Fourier transform. The comparison scale is set by the
height \(h\) of the strip. Matching the leading singular terms of
\(v(k)\) and a multiple of \(\tanh(\pi k/(2h))\) gives a function to
which we can apply the maximum principle.

\begin{proposition}\label{prop:comparison}
Let \(v\) be odd, real and nondecreasing on the real line, and
holomorphic on \(|\Im k|<h\), where \(h>0\). Suppose \(v\to\pm a\),
\(a>0\), as \(\Re k\to\pm\infty\), uniformly for \(0\le\Im k\le h\).
Suppose also
that \(v\) extends locally across the upper edge except at \(ih\), that
\(\Im v(x+ih)\le0\) for real \(x\ne0\), and that
\[
             v(k)=(p+o(1))/(k-ih),\qquad p>0,
\]
uniformly on lower semicircles tending to \(ih\). Put \(b=\pi/h\).
In each of dimensions four and five there are integrable radial
densities \(f\) and \(f_{\rm ref}\) whose Fourier transforms are,
respectively,
\[
             \frac{v(k)}{k},\qquad \frac{a}{k}\tanh(bk/2)
             \qquad(k\ge0).
\]
They satisfy \(f(s)>(1-\pi^{-2})f_{\rm ref}(s)>0\) for every \(s>0\).
\end{proposition}

\begin{proof}
Set \(c=bp/2\). The function \(D(k)=c\tanh(bk/2)-v(k)\) has
nonnegative imaginary part on \(0<\Im k<h\). Indeed its imaginary
part vanishes on the real axis, is nonnegative on the upper boundary off
\(ih\), and tends uniformly to zero at both ends. On an excised lower
semicircle of radius \(\epsilon\) about \(ih\) its negative part is
\(o(1/\epsilon)\), since the leading terms cancel. At any fixed
interior point the harmonic measure of that arc is \(O(\epsilon)\).
To see this, enlarge the domain to \(\Im w<0,\ |w|>\epsilon\), where
\(w=k-ih\): the map \(w\mapsto w+\epsilon^2/w\) takes the arc to
\([-2\epsilon,2\epsilon]\) on the boundary of a half-plane. Its
Poisson integral gives the asserted upper bound. The maximum principle
on truncated strips, first removing the ends and then shrinking the
semicircle, proves the claim.

The map \(k\mapsto z=e^{bk}\) takes the strip onto the upper
half-plane. The function
\[
 F(z)=c\tanh\!\left(\frac{\log z}{2}\right)-v(b^{-1}\log z),
\]
with the principal logarithm, has nonnegative imaginary part.
Let \(\omega\) be its Herglotz measure in the convention with Cauchy
kernel \((x-z)^{-1}\). The function \(F\) is real and analytic
across \((0,\infty)\), where its limits at zero and infinity are
\(-(c-a)\) and \(c-a\). Hence \(\omega\) is supported on
\(( -\infty,0]\). On \(( -\infty,0)\setminus\{-1\}\) analytic
continuation and Stieltjes inversion give
\(d\omega(x)=\pi^{-1}\Im F(x+i0)\,dx\)
\cite[\S2]{LP}, \cite[pp.~18--33]{Donoghue}.
At \(-1\) the leading singular terms cancel, giving
\(F(z)=o(|z+1|^{-1})\) in a nontangential approach, so the atom
there vanishes. The finite limit at zero on the positive real axis
excludes an atom at zero by the Herglotz representation.

Let \(\omega^-\) be the image of \(\omega\) under reflection, and
put \(d\lambda(t)=t^{-1}\,d\omega^-(t)\) on \((0,\infty)\).
Subtracting the value of \(F\) at a positive point and letting that
point decrease to zero gives, by monotone convergence and analytic
continuation,
\[
 F(z)=-(c-a)+\int_{(0,\infty)}\frac{z}{z+t}\,d\lambda(t).
\]
Here the finite limit at positive infinity eliminates the
nonnegative linear term in the representation. Letting \(z\to+\infty\)
then gives \(\lambda((0,\infty))=2(c-a)\), so \(c\ge a\).

Let \(\eta\) be the image of \(\lambda/(2a)\) under
\(t\mapsto b^{-1}\log t\). When \(t=e^{by}\), one has \(dt/t=b\,dy\)
and \(\Im F(-e^{by}+i0)=-\Im v(y+ih)\) for \(y\ne0\), since the
hyperbolic-cotangent term is real there. Thus
\[
 d\eta(y)=\frac{b}{2\pi a}\bigl[-\Im v(y+ih)\bigr]\,dy
 \quad(y\ne0),\qquad \eta(\{0\})=0.
\]
The sign on the upper edge gives nonnegativity and
\(v(-\bar k)=-\overline{v(k)}\) gives symmetry. With \(z=e^{bk}\) and
\(t=e^{by}\), the identity
\(z/(z+t)=\bigl(1+\tanh(b(k-y)/2)\bigr)/2\) yields
\begin{equation}\label{eq:subtract}
 \frac{v(k)}{a}=M\tanh(bk/2)
      -\int_{\mathbb R}\tanh(b(k-y)/2)\,d\eta(y),
 \qquad M=c/a,\quad \eta(\mathbb R)=M-1 .
\end{equation}
If \(D\) is constant, oddness gives \(D=0\): then \(c=a\),
\(\eta=0\), and \(v(k)=a\tanh(bk/2)\).

Let \(l_b(k)=(b/4)\sech^2(bk/2)\). Differentiating
\eqref{eq:subtract} and using \(v'\ge0\) gives
\[
 \frac{v'}{2a}+l_b*\eta=Ml_b,\qquad
 \int_{\mathbb R}\frac{l_b(k-y)}{l_b(k)}\,d\eta(y)\le M .
\]
For fixed \(y\) the ratio tends to \(e^{by}\) as \(k\to+\infty\).
Fatou's lemma gives \(\int e^{by}\,d\eta(y)\le M\). Since \(\eta\)
is symmetric and has mass \(M-1\), it follows that
\[
 \int(\cosh(by)-1)\,d\eta(y)\le1,\qquad
 I_2:=\int y^2\,d\eta(y)\le 2/b^2 .
\]

Set
\[
 J(s)=\int(1-\cos(sy))\,d\eta(y),\qquad
 C(s)=\frac{ah}{2\pi^2s\sinh(hs)}\quad(s>0).
\]
The substitution \(u=(1+e^{-bk})^{-1}\) in the Fourier integral for
\(l_b\) gives the beta integral and hence \(\widehat l_b(s)=hs/\sinh(hs)\)
\cite[\S\S5.5, 5.12]{DLMF}. Transforming the convolution identity gives
\(\widehat{v'}(s)=2ahs(1+J(s))/\sinh(hs)\).
In three dimensions define
\[
       f_3(s)=\frac{\widehat{v'}(s)}{4\pi^2s^2}=C(s)(1+J(s)).
\]
This function is integrable in three dimensions since \(J\) is
bounded. We verify its Fourier transform directly.
The spherical Fourier formula gives
\(k\widehat f_3(k)=4\pi\int_0^\infty s f_3(s)\sin(ks)\,ds\).
Differentiating under the integral and applying one-dimensional cosine
inversion gives \(v'(k)\); both primitives vanish at zero. Thus the
forward transform recovers the whole multiplier. With \(J=0\) the same
calculation gives \(C\) for the radial multiplier \(a\tanh(bk/2)/k\),
with value \(ab/2\) at zero.

To pass from three to five dimensions we use the radial differentiation
identity (cf.~\cite[Theorem~1.1]{GT}). In the present normalization
it suffices to compare the radial derivatives, since projection over a
two-dimensional plane sends a radial density \(f_5\) to
\(2\pi\int_s^\infty r f_5(r)\,dr\). Put
\[
 L(s)=-C'(s)/C(s)=1/s+h\coth(hs)>h,\qquad
 C_5(s)=-\frac{C'(s)}{2\pi s}>0,\quad
 f_5(s)=-\frac{f_3'(s)}{2\pi s}.
\]
The finite second moment gives \(J'(s)=\int y\sin(sy)\,d\eta(y)\).
Since \(\cos u+t\sin u\le\sqrt{1+t^2}\le1+t^2/2\), taking
\(u=sy\) and \(t=y/L(s)\) gives
\[
 \frac{f_5(s)}{C_5(s)}
   =1+J(s)-\frac{J'(s)}{L(s)}
   \ge 1-\frac{I_2}{2L(s)^2}
   \ge 1-\frac{1}{b^2L(s)^2}>1-\frac{1}{\pi^2}.
\]
Since \(f_3(\infty)=0\), the three-dimensional marginal of \(f_5>0\)
is \(f_3\). Tonelli gives integrability, and radial symmetry gives
the transform \(v(k)/k\) in dimension five; likewise for the reference
density. In dimension four the density is
\(f_4(s)=\int_{\mathbb R}f_5\bigl(\sqrt{s^2+u^2}\bigr)\,du\), and this
integral converges at every positive radius: \(J\) is bounded, \(J'\) is
bounded since \(\int|y|\,d\eta<\infty\), and \(C,C'\) decay exponentially.
These continuous versions are the densities meant in
Theorem~\ref{thm:positive}. Projection over one coordinate preserves the
strict comparison in dimension four.
\end{proof}

For \(v=V\), Proposition~\ref{prop:edge} supplies the strip hypotheses
with \(p=3\), and Lemma~\ref{lem:real} gives \(V'>0\). The density has
mass \(\phi(0)=1\). Independently of positivity, the even primitive
\(G\) of \(V\), with \(G(0)=0\), extends \(H\) to \(|q|<h^2\) by
\(H(-k^2)=-G(k)\). Proposition~\ref{prop:edge} gives
\[
 \frac{d}{ds}H(s^2)=-iV(is)\sim\frac{3}{h-s}\qquad(s\uparrow h).
\]
The divergent integral identifies both the positive real endpoint
and the Taylor radius as \(h^2\). This proves
Theorem~\ref{thm:positive}.

\section{The moment inequalities}\label{sec:quadrature}

Let \(\mu\) be the probability law obtained from \(f_4(|y|)\,dy\)
by \(t=|y|^2/4\). Since \(|S^3|=2\pi^2\), its density is
\(16\pi^2t f_4(2\sqrt t)>0\) for \(t>0\). Applying
\eqref{eq:radial-moments} at \(n=2\) with \(t=S^2/4\) gives
\begin{equation}\label{eq:geometry-moments}
 \mu_j=\int t^j\,d\mu(t)
    =j!(j+1)!\,[q^j]2H'(q)
    =2((j+1)!)^2[q^{j+1}]H(q) .
\end{equation}
For \(N\ge1\), let \(L_N\) be the infimum of \(\int t^{N+1}\,d\nu(t)\)
over positive measures \(\nu\) on \([0,\infty)\) satisfying
\(\int t^j\,d\nu(t)=\mu_j\) for \(0\le j\le N\).
As above, \(a=\lim_{r\to\infty}V(r)\) and \(h=\sqrt R\).

\begin{theorem}\label{thm:geometry-quadrature}
Write \(N+1=2k+e\), where \(e\in\{0,1\}\), put \(K=1-\pi^{-2}\), and set
\[
 c=\frac{4a}{\pi h},\qquad
 D_j^{(e)}=\det\big[(e+i+l)!\,(e+i+l+1)!\big]_{0\le i,l<j},
 \qquad D_0^{(e)}=1 .
\]
The minimum \(L_N\) is attained by Gaussian quadrature if \(e=0\)
and by Radau quadrature with fixed node zero if \(e=1\). The actual
next moment exceeds this minimum by
\begin{equation}\label{eq:geometry-margin}
 d_N:=\mu_{N+1}-L_N
 >Kc\,h^{-2(N+1)}\frac{D_{k+1}^{(e)}}{D_k^{(e)}}>0 .
\end{equation}
\end{theorem}

\begin{proof}
Let \(P_k\) be the monic polynomial of degree \(k\) orthogonal to
lower degrees for \(t^e\,d\mu\). It exists and minimizes the squared
monic norm since \(\mu\) has positive density on \((0,\infty)\).
It has \(k\) distinct positive zeros: otherwise the product of its
sign-changing factors \(t-r\) on \((0,\infty)\) would have degree
less than \(k\) and nonzero pairing with \(P_k\).
Interpolate on its zeros, adding zero if \(e=1\), and integrate the
interpolant against \(\mu\). The resulting rule \(\tau_N\) is exact
through degree \(N\): division by \(t^eP_k\) leaves a quotient of
degree at most \(k-1\), whose contribution vanishes by orthogonality.
Exactness on the squares of the cardinal polynomials gives positive
weights. Now \(t^eP_k^2\) is monic of degree \(N+1\), nonnegative on
the half-line and zero on the nodes. Its lower terms integrate to the
same value for every measure with the prescribed moments. Thus \(\tau_N\)
attains \(L_N\), and
\[
 d_N=\int t^e P_k(t)^2\,d\mu(t)
 =\frac{\det[\mu_{e+i+l}]_{0\le i,l\le k}}
        {\det[\mu_{e+i+l}]_{0\le i,l<k}} .
\]
The last identity is the Schur complement of the lower-degree Gram
matrix in the Gram matrix through degree \(k\).

To bound this norm, put \(b=\pi/h\). Logarithmic differentiation of
the product for \(\cosh(b r/2)\) \cite[\S4.36]{DLMF} gives the comparison multiplier
\[
 \frac{a}{r}\tanh(br/2)=\frac{4a}{b}\sum_{m\ge0}
       \frac{1}{r^2+(2m+1)^2 h^2}.
\]
The Laplace integral writes each resolvent as a positive mixture of
Gaussian multipliers. Their inverse measures sum to the reference
measure, since their masses sum to its multiplier at zero. Dividing
the first term by its mass \(c\) gives
\(
 h^2/(h^2+r^2)=\int_0^\infty e^{-u}e^{-ur^2/h^2}\,du.
\)
The four-dimensional Gaussian has covariance \(2uI/h^2\), so its
squared radius divided by four has law \(uZ/h^2\), with \(Z\) of
density \(ze^{-z}\) on \(z>0\). If \(U\) is an independent unit
exponential variable, the first term pushes forward to \(c\) times the law of
\(X/h^2\), where \(X=UZ\) and \(\mathbb E X^j=j!(j+1)!\).

In dimension four, Proposition~\ref{prop:comparison} gives
\(f_4(s)>K f_{\rm ref}(s)\) for \(s>0\). The weight \(t^eP_k(t)^2\)
is positive except at finitely many points of \((0,\infty)\). Integrating
with this weight after the radial pushforward and retaining the first
resolvent gives
\[
 d_N>Kc\,h^{-2(N+1)}
       \mathbb E\!\left[X^e\big(h^{2k}P_k(X/h^2)\big)^2\right].
\]
The polynomial in parentheses is monic in \(X\). The minimum of this
weighted squared norm over all monic polynomials of degree \(k\) is
\(D_{k+1}^{(e)}/D_k^{(e)}\), by the same Gram determinant identity.
Both determinants are positive since \(X\) has positive density on
\((0,\infty)\). This proves \eqref{eq:geometry-margin}.
\end{proof}

There is an equivalent inequality for the reciprocal nodes. Give a node
\(t\) of \(\tau_N\) its weight multiplied by \(t^N/\mu_N\), discard the
zero node if present, and set \(y=\mu_{N+1}/(\mu_N t)\). This defines a
probability on \(k\) positive nodes. Its mean of \(1/y\) is
\(L_N/\mu_{N+1}<1\), including when \(k=1\).
Let \(J\) be multiplication by \(y\) in the orthonormal polynomial
basis starting at \(1\), with positive leading coefficients. For \(k=1\),
lowering its single entry by one gives \(\mu_{N+1}/L_N-1=d_N/L_N>0\).
For \(k\ge2\) write
\[
 J=\begin{pmatrix}a_0&\beta_1 e_1^{\mathsf T}\\
                   \beta_1 e_1&B\end{pmatrix},
 \qquad a_0=\mathbb E y,\qquad \beta_1^2=\operatorname{Var}(y)>0 ,
\]
where \(e_1\) is the first coordinate vector of the tail. Since \(J\)
is positive definite, taking the first entry of its inverse gives
\[
 (a_0-\beta_1^2(B^{-1})_{11})^{-1}
    =(J^{-1})_{11}=\mathbb E(1/y)=L_N/\mu_{N+1}.
\]
Consequently \eqref{eq:geometry-margin} reads
\[
 \frac{a_0-1}{\beta_1^2}-(B^{-1})_{11}
 =\frac{d_N}{\beta_1^2L_N}
 >\frac{Kc}{\beta_1^2L_N}\,h^{-2(N+1)}
       \frac{D_{k+1}^{(e)}}{D_k^{(e)}} .
\]
Thus \(J\) remains positive definite when its first diagonal entry is
lowered by one. The bound controls the indicated entry of \(B^{-1}\),
not its operator norm.

\section{Certified bounds on the strip}\label{sec:numeric}

Let $\delta=1/32$ and $h=h_n$. Split the integral $K$ of
Lemma~\ref{lem:strip} into $K_0$, $K_1$ and $K_2$ over
$0<|x|<\delta$, $\delta\le |x|\le8$ and $|x|>8$, respectively.
Each integral includes both halves of the real axis and the factor
$1/(\pi(n+1))$.

\begin{lemma}\label{lem:strip-bounds}
For each $n=3,\ldots,9$, the normalized solution has the following
properties.
\begin{enumerate}
\item There are heights $13/5<h_-\le h\le h_+<H<5$. The disk about
the origin overlaps the half-disk about $ih$ as specified in
Section~\ref{sec:cover}.
\item The germ continues across $[\delta,8]+i[0,H]$ on a chain of
overlapping Taylor disks together with the disk at the origin, and
$K_1<2/3$.
\item At the right endpoint, $V(8)>3/2$, $V(8)-(n-1)/8>7/5$ and
$0<V'(8)<1/800$. The continuation to $|x|\ge8$ satisfies $K_2<1/20$.
\end{enumerate}
The bounds on the three integrals and their sum are given in
Table~\ref{tab:strip-bounds}.
\end{lemma}

\begin{table}[htbp]
\centering
\caption{Upper bounds for the three parts of the strip integral and their sum.}
\label{tab:strip-bounds}
\begin{tabular}{c|cccc}
$n$ & $K_0$ & $K_1$ & $K_2$ & $K$\\ \hline
  3 & 0.0238 & 0.4213 & 0.0342 & 0.4792 \\
  4 & 0.0215 & 0.4750 & 0.0325 & 0.5289 \\
  5 & 0.0198 & 0.5035 & 0.0331 & 0.5563 \\
  6 & 0.0184 & 0.5184 & 0.0352 & 0.5719 \\
  7 & 0.0173 & 0.5404 & 0.0384 & 0.5960 \\
  8 & 0.0163 & 0.5640 & 0.0427 & 0.6229 \\
  9 & 0.0155 & 0.5987 & 0.0479 & 0.6620 \\
\end{tabular}
\end{table}

\begin{proof}
On the first interval we integrate the bound for the regular part of
$V$ in Section~\ref{sec:positive}. On the second interval each Taylor
disk provides an upper bound for $|\Im V(x+ih)|$ on a whole subinterval.
On the last interval we integrate an exponential upper bound obtained
from the two endpoint values. The disk tests, the subdivision and the
tail estimate are given below.

For the table we use dyadic enclosures of the heights, endpoint values
and boundary values. The 210 columns give 840 boundary intervals over
the seven dimensions. With $\pi>314/100$, the three upper bounds
in each row are rational. Each entry is rounded upwards to four
decimal places. For the last column we sum the rational bounds
\emph{before} rounding. The largest upper bound for $K$ is $0.6620$.
Starting from the Taylor series of the normalized germ,
\texttt{VerifyStrip.py} computes interval enclosures on the disks
and at the real endpoint. The program \texttt{VerifyStripData.py}
checks that the stored dyadic bounds enclose the computed heights,
endpoint data and boundary values on all 840 intervals. From these
bounds, \texttt{VerifyStripTable.py} computes the three contributions
and their sum using rational arithmetic.
\end{proof}

\subsection{Validated Taylor expansions}
\emph{The disk at the origin.} We bound both series on a disk centered at the origin. For $\rho>0$ let $P,B$ bound the
sums of $|p_j|\rho^j,|b_j|\rho^j$ through degree $N$. The full sums
are bounded by nonnegative $X,Z$ whenever
\begin{equation}\label{eq:origin-test}
 P+\frac{XZ}{2N+2}\le X,\qquad
 B+\frac{\rho X(1+Z)+nZ^2}{n+2N+2}\le Z.
\end{equation}
Assume the bounds through degree $m\ge N$. In
$(2q\partial_q+n)b=qp(1+b)-nb^2$, the coefficients through degree
$m+1$ on the right involve only entries through $m$, since $b_0=0$.
Dividing by $n+2j$ for $j>N$ bounds the new $b$ tail by the second
fraction, giving the bound $Z$ through $m+1$. Now $2qp'=pb$ uses this
extended $b$ bound and $p$ through $m$, again since $b_0=0$.
Its tail is at most the first fraction.
Induction proves absolute convergence and bounds the Taylor errors
by $(X-P)(|q|/\rho)^{N+1}$ and $(Z-B)(|q|/\rho)^{N+1}$ on the disk.
For $N=0$ take $(P,B,X,Z)=(1,0,4/3,1/2)$ and $\rho=(n+4)/8$.
Both tests are equalities, giving a uniform initial disk.

\emph{Disks away from the origin.}
The two dependent variables in the computation are $A=V$ and $B=V'/V$.
Where $kV(k)\ne0$, their equations are
\[
 A'=AB,\qquad B'=B\{(n-1)/k-nB-A\}.
\]
Here $B$ has a pole at zero. The initial data for $A,B$ are therefore evaluated at a point in the disk about zero with $V\ne0$. All later disks in the computation avoid $k=0$. The real and complex interval operations use Arb \cite{arb}. Disk centers and trial radii are binary rationals. A proposed disk contributes to the proof only after its containment and error inequalities have been checked with outward rounding. The verified cover initializes $A$ and $B$ from the Taylor series for
$p$ and $b=2qp'/p$ on the disk about zero, with the remainder bounds
just proved. Section~\ref{sec:cover} gives the parameters of this disk
and the starting values for the continued solution.

For a disk centered at $k_0$, take $0<R<|k_0|$ and write $z=(k-k_0)/R$. Let $a_j,b_j$ be the formal Taylor coefficients of $A,B$ in $z$, respectively. The differential equation determines each coefficient of degree $j+1$ from those of degrees at most $j$. For a chosen degree $N$, compute upper bounds
\[
 P\ge\sum_{j=0}^N|a_j|,\qquad Q\ge\sum_{j=0}^N|b_j|,
 \qquad D=\frac{n-1}{|k_0|-R}.
\]
The geometric series for $(n-1)/(k_0+Rz)$ has sum of absolute coefficients $D$. We accept the disk if
\begin{equation}\label{eq:taylor-test}
 2R(D+2nQ+2P)<N+1 .
\end{equation}
This one inequality bounds both Taylor remainders. Indeed, suppose the sums through degree $m\ge N$ are at most $2P$ and $2Q$. For degrees $N+1$ through $m+1$, integration of the differential equation divides each product coefficient by an integer at least $N+1$. The sum of absolute coefficients of a product is bounded by the product of the corresponding sums. The two tails through degree $m+1$ are therefore bounded by
\[
 \frac{R(2P)(2Q)}{N+1}\le P,\qquad
 \frac{R(2Q)(D+2nQ+2P)}{N+1}\le Q.
\]
Adding the first $N+1$ coefficients proves the induction step, and the bounds through degree $N$ start the induction. The series converge absolutely on the closed unit disk, solve the differential equation on its interior, and agree there with the initial germ by uniqueness. For $|z|\le1$, truncation at degree $N$ gives errors at most $P|z|^{N+1}$ and $Q|z|^{N+1}$, respectively. All these estimates hold for each exact initial value in the input intervals.

\subsection{A single disk cover for the strip estimates}\label{sec:cover}
The cover begins with an origin disk that meets the axial half-disk. The program checks \eqref{eq:origin-test} at degree
$3000$ with $X=2P$, $Z=2B$ and $\rho=R^2$. One evaluation of
$V(ir)=ir p(r^2)$ gives the height bounds in
\eqref{eq:height-enclosure}. The tested inequalities are
\[
 13/5<h_-,\quad 0<r<h_-,\quad h_+<H<5,\qquad
 \delta^2+r^2<R^2,\qquad
 \delta^2+(h_+-r)^2<(h_-/39)^2.
\]
Here $R$ denotes the radius of the disk in the $k$-plane. Thus $|k|<R$ covers the first column up to height $r$. The axial
half-disk covers the rest up to $h$, and the two solutions agree
near $ir$.

On $\delta\le\Re k\le8$ the program covers the rectangle up to height $H$ by consecutive vertical columns. Each column starts on the real axis or at a height for which the rectangle below its starting edge is contained in the origin disk. At a starting point in that disk the initial data are $A=kp(-k^2)$ and $B=(1+b(-k^2))/k$. A chain of Taylor disks follows the left edge up to $H$. At each step the program may decrease the column width. The center is the lower left vertex of the slab, so containment of the upper right vertex proves containment of the entire slab at its final width. Along a common vertical edge the adjacent continuations agree at the base and hence along the edge by analytic uniqueness. The same argument at $\Re k=\delta$ identifies the rectangular solution with the axis column. Reflection supplies the remaining quadrants.

The same disks bound the compact part of the integral $K$. The program divides the top of each column into four equal intervals. On each such interval $[a,b]$ it evaluates the last Taylor polynomial and its remainder on the whole box $[a,b]+i[h_-,h_+]$, after checking containment in the Taylor disk. If $M$ bounds $|\Im V|$ there, the normalized contribution is at most
\[
 \frac{2(b-a)}{\pi(n+1)}(1+b^2/h_-^2)^2 M .
\]
These intervals partition $[\delta,8]$. Summing the upper bounds gives the compact estimate in Section~\ref{sec:positive}. All evaluations use the branch determined by the cover. For the rational
table we round the height bounds outwards again when evaluating the
weights and the tail bound. Each bound for $|\Im V(x+ih)|$ is obtained
on the original interval enclosure of $h$.

The interval calculation uses Taylor degree $90$ for $3\le n\le7$ and $136$ for $n=8,9$.

\subsection{The ends of the strip from two real values}
Write $a=V(8)$ and $D=V'(8)$. Real-axis disks verify $a>3/2$, $a-(n-1)/8>7/5$ and $0<D<1/800$. For $x=8+t$, $t\ge0$, divide $V(x)^{n-1}V'(x)=x^{n-1}e^{-G(x)}$ by the same identity at $8$. Since $V(x)\ge a$ and $G(x)-G(8)\ge at$,
\[
 0<V'(x)\le D (x/8)^{n-1}e^{-at}\le D e^{-7t/5}.
\]
Starting at a real $x\ge8$, continue vertically while $|V(x+iy)-V(x)|\le1/16$, with $0\le y\le h$. Then $|V(x+iy)|\ge V(x)(1-1/24)$ because $V(x)>3/2$. Integrating $G'=V$ vertically gives $|\Re(G(x+iy)-G(x))|\le5/16$, since $V(x)$ is real and $h<5$. Dividing the radial equations at $x+iy$ and $x$ gives
\[
 \frac{|V'(x+iy)|}{V'(x)}
 \le (1+25/64)^4(1-1/24)^{-8} e^{5/16}<8.
\]
Vertical integration now gives $|V(x+iy)-V(x)|\le8hD e^{-7t/5}<1/16$. This strict inequality and the lower bound on $|V|$ allow continuation through $y=h$ by the regular system for $G,V$. Neighboring vertical segments agree by uniqueness from the real axis and join the compact cover at $x=8$. Together with the finite real limit of $V$ this proves boundedness at the ends. Reflection gives the estimates at the left end.

In particular $|\Im V(8+t+ih)|\le8hD e^{-7t/5}$. The weight satisfies $(1+(8+t)^2/h^2)^2\le(1+64/h^2)^2(1+t/8)^4\le(1+64/h^2)^2 e^{t/2}$. After integration and normalization the contribution of the two ends is at most
\[
 \frac{160h_+D}{9\pi(n+1)}(1+64/h_-^2)^2<\frac1{20},
\]
where the last inequality is checked from the real data in each dimension.

\subsection{Reproducing the calculations}

The computational supplement is distributed with this article.
After installing the versions listed in \texttt{requirements.txt},
run the following command from its root directory.
\begin{verbatim}
python VerifySupplement.py --jobs 3
\end{verbatim}
This command checks the 840 boundary intervals against the Taylor
disks, reproduces Table~\ref{tab:strip-bounds}, and verifies the
polynomial identity and sign used in Section~\ref{sec:high}. For the
90 determinant signs in Section~\ref{sec:finite}, it runs two
implementations. The interval recurrence uses 1,550 decimal digits
for $n=10$ and 380 digits for $11\le n\le99$. In dimension ten
it also checks both endpoints of the displayed enclosure.
The reference outputs for these calculations are in the
\texttt{Results} directory of the supplement.

\section*{Declaration on the use of AI tools}
The mathematical ideas, results, and proofs in this paper are due to the authors.
Claude (Anthropic) and ChatGPT (OpenAI) were used to assist with checks
of the formal consistency of mathematical arguments and with improvements
to the language and presentation throughout the manuscript.
Codex (OpenAI) and Claude Code (Anthropic) were used to assist with
 numerical and symbolic computations in Python.
All AI-assisted suggestions and computational outputs
incorporated into the manuscript were critically reviewed and independently
verified by the authors, who take full responsibility for its contents.

{\small
\medskip
\noindent\textsc{Mirel Caib\u{a}r}\\
Department of Mathematics, The Ohio State University,\\
1760 University Drive, Mansfield, OH 44906, USA\\
\emph{Email address:} \href{mailto:caibar@math.ohio-state.edu}{\texttt{caibar@math.ohio-state.edu}}

\medskip
\noindent\textsc{Andrea Loi and Roberto Mossa}\\
Dipartimento di Matematica e Informatica, Universit\`a di Cagliari,\\
Via Ospedale 72, 09124 Cagliari, Italy\\
\emph{Email addresses:} \href{mailto:loi@unica.it}{\texttt{loi@unica.it}} (A.~Loi),
\href{mailto:roberto.mossa@unica.it}{\texttt{roberto.mossa@unica.it}} (R.~Mossa)
\par}
 \end{document}